\documentclass[11pt,letterpaper]{article}
\usepackage[T1]{fontenc}
\usepackage{lmodern}
\usepackage[margin=1in]{geometry}
\usepackage{amsmath,amssymb,amsthm,mathtools,mathrsfs}
\usepackage{graphicx,subfig,float,booktabs,microtype,enumitem}
\DeclareGraphicsExtensions{.pdf}
\usepackage[hidelinks]{hyperref}
\usepackage{xcolor}
\usepackage{placeins}
\newtheorem{thm}{Theorem}[section]
\newtheorem{lem}[thm]{Lemma}
\newtheorem{prop}[thm]{Proposition}
\newtheorem{cor}[thm]{Corollary}

\newcommand{\xx}{\mathbf{x}}

\allowdisplaybreaks
\begin{document}

\title{An adaptive entropy-weighted sequential quadratic Hamiltonian optimization framework for nonlinear viscoelastic photoacoustic tomography}
\author{Madhu Gupta\thanks{Department of Mathematics, Indian Institute of Technology, Gandhinagar, Gujarat, India. \url{madhu.gupta@iitgn.ac.in}}
\and Anwesa Dey\thanks{Department of Mathematics, University of Utah, Salt Lake City, Utah, UT, USA. \url{anwesary@math.utah.edu}}
\and Prapti Tala\thanks{Department of Mathematics, Indian Institute of Technology, Gandhinagar, Gujarat, India. \url{prapti.tala@iitgn.ac.in}}
\and M. Farooq Wahab\thanks{Department of Chemistry, The University of Texas at Arlington, Arlington, TX, USA. \url{mfwahab@uta.edu}}
\and Souvik Roy\thanks{Department of Mathematics, The University of Texas at Arlington, Arlington, TX, USA. \url{souvik.roy@uta.edu}}}
\date{}
\maketitle
\begin{abstract}
We develop an adaptive entropy-weighted sequential quadratic Hamiltonian (AE-SQH) method for initial-pressure reconstruction in photoacoustic tomography governed by a nonlinear viscoelastic wave equation. The Westervelt-type pressure model retains the leading finite-amplitude correction, and an exponential relaxation kernel represents hereditary attenuation. Recursive memory discretization and a consistent discrete adjoint support a coupled augmented Hamiltonian with amplitude, sparsity, adaptive spatial and normalized weighted entropy penalties. We establish regularizer bounds, sufficient decrease, and stationarity under fixed or summably varying weights. Spatial majorization yields an exact block-energy balance for periodic weight refreshes; a relative entropy-drift condition and controlled inner residuals imply self-consistent frozen-weight stationarity and a quantitative best-residual bound. Independent fine-grid simulations use tissue-inspired acoustic coefficients in the weakly nonlinear regime and separate validation of regularization parameters. On a $150\times150$ grid, seven matched clean-data comparisons yield mean structural similarity (SSIM) values of $0.9175$, $0.6014$, and $0.7202$ for AE-SQH, lossless time reversal, and standard SQH, respectively. AE-SQH reduces the mean squared error by $29.9\%$ relative to lossless time reversal and by $17.5\%$ relative to standard SQH. Eight noisy-data comparisons yield mean AE-SQH SSIM $0.9168$. Partial-view experiments attain SSIM $0.93395$ and $0.90854$ at $270^\circ$ and $180^\circ$. Controlled sound-speed and memory-strength perturbations quantify model sensitivity. The energy balances of 322 complete clean-data refresh blocks illustrate the periodic-refresh analysis. These results evaluate adaptive reconstruction for attenuating, weakly nonlinear propagation.
\end{abstract}

\medskip

\section{Introduction}\label{sec:intro}
Photoacoustic tomography (PAT) combines the optical absorption contrast of biological tissue with the spatial resolution of ultrasound imaging. Under thermal and stress confinement, the absorption of a short optical pulse induces a local pressure rise through thermoelastic expansion. The resulting initial pressure is proportional to the product of the Gr\"uneisen parameter, optical absorption coefficient and local optical fluence. Acoustic waves carry this information to detectors surrounding the object \cite{bell80,Gao12,scherzer15,wang09,TarvainenCox2024}. The recovery of the initial pressure from time-resolved acoustic measurements constitutes the acoustic inverse problem of PAT and provides the foundation for quantitative optical reconstruction \cite{ammaribjk10,anastasiozmr07,kuchment14book,moonzangerlip19}. Accurate recovery therefore depends on a representation of the propagation dynamics that preserves the relationship between the initial pressure and the recorded wave field.

Classical inversion methods for PAT are based on spherical means, integral reconstruction formulas, eigenfunction expansions and time reversal. Analytical formulas provide efficient reconstruction under appropriate assumptions on acquisition geometry and acoustic propagation \cite{kuchment14book,moonjop16,hwangjmp24,knoxm20,liuu15,moonsiims23}. Time reversal extends computational reconstruction to heterogeneous acoustic speeds by propagating recorded boundary data into the imaging region. Hristova et al. \cite{hristovakn08} and Stefanov and Uhlmann \cite{stefanovu09} established fundamental results for wave-based reconstruction in heterogeneous media. The stability and accuracy of these procedures depend on the propagation model, observation time and visibility of the source singularities. The survey by Poudel et al. \cite{PoudelLouAnastasio2019} places analytical and time-reversal methods within a broader framework of numerical inversion and highlights the role of iterative, model-based approaches for incorporating acoustic heterogeneity, detector characteristics and regularization.

Acoustic attenuation introduces a frequency-dependent transformation of the photoacoustic signal. The higher-frequency components, which encode fine spatial features, experience preferential attenuation during propagation, and their recovery affects both the spatial resolution and quantitative accuracy of PAT \cite{Treeby2013Filtering}. Treeby et al. \cite{TreebyZhangCox2010} developed an attenuation-compensated time-reversal method based on a power-law absorbing equation of state that represents absorption and dispersion separately. Huang et al. \cite{Huang2012Heterogeneity} incorporated heterogeneous acoustic properties into this approach and studied attenuation correction in media containing materials with distinct acoustic characteristics. The latter study illustrates the importance of constitutive parameter information in attenuation compensation. Time-variant filtering provides an efficient alternative for power-law absorption and dispersion with spatially homogeneous attenuation parameters \cite{Treeby2013Filtering}. These approaches establish the importance of attenuation-aware inversion; amplification of attenuated frequency components also motivates regularization when recovering fine-scale pressure information.

The mathematical treatment of attenuation in PAT includes local damping, frequency-dependent constitutive relations and time-nonlocal wave equations \cite{Ammari2012,elbauss17,moonip24,kowars12,nachmansw90}. Homan and Palacios \cite{homan13,palacios16} studied initial-data reconstruction for damped acoustic equations with spatially dependent coefficients. Acosta and Palacios \cite{AcostaPalacios2018MemoryTAT} developed a reconstruction theory for an integro-differential wave equation describing acoustic attenuation in heterogeneous media. Kaltenbacher and Schlintl \cite{KaltenbacherSchlintl2022FractionalPAT} developed fractional time stepping and adjoint-based gradient computation for identifying the initial data in a linearly fractionally damped wave equation. More recently, Moon et al. \cite{MoonDeyRoy2026} studied PAT with spatially varying sound speed and time-dependent damping. These studies establish complementary foundations for the treatment of temporal memory, time-dependent attenuation and iterative inversion. Their respective propagation models motivate the integration of pressure-dependent inertia and hereditary damping into a single computational reconstruction framework.

The physical basis of the present acoustic model is the pressure-form Westervelt equation, which describes compressional waves with quadratic acoustic nonlinearity \cite{Enflo2002,KaltenbacherNonlinear2015}. The coefficient of the quadratic pressure term is governed by the acoustic nonlinearity parameter $B/A$, ambient density and sound speed. Measurements of $B/A$ in biological media \cite{LawFrizzellDunn1985} provide a physical scale for the leading nonlinear correction. The small acoustic amplitudes encountered in conventional biomedical PAT support linear acoustics as the leading-order propagation description \cite{TarvainenCox2024}. The Westervelt-type term retains the leading quadratic finite-amplitude correction to this description. In the formal limit of vanishing pressure scale, the quadratic term vanishes and the equation reduces to the linear viscoelastic wave equation, with hereditary attenuation retained. This model hierarchy provides a unified setting for developing the initial-pressure inversion, its discrete adjoint and adaptive optimization in the presence of pressure-dependent inertia. The numerical study uses a reference pressure of $10$ kPa, for which the calibrated nonlinearity coefficient is of order $10^{-5}$. The mathematical development treats the nonlinear forward operator, and the numerical evaluation addresses reconstruction in the physically motivated weakly nonlinear regime. In addition, tissue attenuation exhibits frequency dependence associated with relaxation processes and viscoelastic behavior \cite{nachmansw90,GuJing2020Acoustics,Parker2022PowerLaws}. Kaltenbacher, Meliani and Nikoli\'c \cite{KaltenbacherMelianiNikolic2024WesterveltMemory} analyze Westervelt-type equations with nonlocal dissipation, providing a mathematical framework for hereditary nonlinear acoustic models.

We combine these physical mechanisms in a constant-density, heterogeneous-speed pressure equation with a quadratic Westervelt-type term and an exponential memory kernel. The memory contribution accounts for the influence of earlier pressure-velocity gradients on the current propagation. A single exponential represents one relaxation time, with a causal evolution and a frequency-dependent complex wave number. Distributed relaxation times underpin broadband power-law attenuation models \cite{Parker2022PowerLaws}; the present single-relaxation model resolves one effective relaxation mechanism. A reference-frequency calibration connects the relaxation parameters to published tissue attenuation values; the corresponding dispersion relation specifies the range of frequencies over which the calibration is informative. The separate space--time dependence of the attenuation coefficient provides a controlled extension for heterogeneous and temporally varying propagation. The exponential kernel also admits an exact auxiliary-variable representation, which supports repeated forward and adjoint evaluations with recursive memory updates. Section~\ref{sec:numericalresult} derives the calibration and relates the dimensionless coefficients to the physical pressure, length and sound-speed scales.

Variational inversion incorporates the propagation equation and prior structural information into the reconstruction functional. Sparsity-promoting regularization has been developed for optical and other tomographic inverse problems \cite{gupta2020sparse,gupta2021sparsity,adesokan2018nonlinear,roy2018optimization}. In PAT, regularized least-squares methods provide a flexible means of integrating acoustic models with image-domain constraints \cite{PoudelLouAnastasio2019,TarvainenCox2024}. Amplitude and sparsity penalties control the pressure magnitude and support, while spatial difference penalties control variations between neighboring pixels. The recovery of sharp interfaces alongside smooth pressure regions motivates a spatially adaptive regularization mechanism. Gaussian functions of neighboring intensity differences are closely related to the edge-sensitive diffusivities of Perona and Malik \cite{PeronaMalik1990}. In this work, we use these differences to construct weights for both a spatial quadratic penalty and a normalized weighted Shannon entropy \cite{Shannon1948}. The entropy term promotes concentration of pressure amplitudes, and the spatial penalty promotes coherence in regions of comparable intensity. Their combined action is incorporated explicitly into the optimization subproblem.

For the numerical inversion, we adopt the sequential quadratic Hamiltonian (SQH) framework \cite{Borzi2023,breit18,breit19,breit19a}, developed for PDE-constrained optimal control and applied to tomographic inversion \cite{Dey2024,Roy2022,Roy2023,Roy2025}. In the initial-pressure problem, the control acts through the initial condition of the wave equation, and the initial adjoint provides the corresponding sensitivity. The conventional separable Hamiltonian permits pointwise control updates. The spatial difference and normalized entropy penalties introduce interactions among the pressure pixels. Our adaptive entropy-weighted SQH (AE-SQH) method incorporates these interactions directly into a coupled augmented Hamiltonian with box constraints. The algorithm uses one adjoint sensitivity per outer iteration and evaluates the complete regularizer within the inner optimization. The pressure iterates determine the edge and entropy weights through periodic refreshes, with a mesh-dependent bandwidth providing sensitivity to local pressure difference quotients. The iteration starts from identically zero pressure.

The contributions of this work are organized around the mathematical imaging problem of recovering spatially coherent initial-pressure fields from boundary measurements governed by a nonlinear viscoelastic wave equation. The first contribution is a recursive pressure--memory discretization and its exact discrete adjoint, together with a local consistency analysis. The second is a coupled adaptive entropy-weighted regularizer for the initial-control Hamiltonian. We establish uniform regularizer and profile-sensitivity estimates and identify the underlying edge-preserving energy of the spatial weights. The third contribution is a convergence analysis for the Hamiltonian iteration, including sufficient decrease, stationarity for fixed and summably varying profiles, and a blockwise energy estimate for periodic weight refreshes that explicitly accounts for entropy variation. A relative entropy-drift condition yields a blockwise residual bound. These results relate the accepted-update stopping rule to projected optimality residuals. Tissue-inspired acoustic calibration and independently discretized synthetic measurements connect the mathematical development to PAT. The seven matched clean-data conditions, noisy-data comparisons in Section~\ref{subsec:noisy}, and partial-measurement and acoustic-coefficient-error experiments in Section~\ref{subsec:additional} assess reconstruction accuracy, structural preservation and model sensitivity. The standard SQH and AE-SQH calculations use a common nonlinear viscoelastic forward model, so their comparison assesses the combined contribution of adaptive spatial and weighted entropy regularization within the Hamiltonian framework. Lossless time reversal provides a comparison with a classical acoustic inversion procedure. The independent validation study selects the regularization strengths for the reconstruction experiments. 

The paper is organized as follows: Section~\ref{sec:computational-model} introduces the acoustic model and its discretization. Section~\ref{sec:control} develops the adaptive regularizer and its mathematical properties. Section~\ref{sec:adjoints} establishes the optimality system and discrete adjoint, and Section~\ref{sec:algorithm} describes the coupled Hamiltonian reconstruction. Section~\ref{sec:convergence} presents the convergence analysis, followed by the numerical study in Section~\ref{sec:numericalresult}. We end with a section on conclusions.

\section{Forward model and numerical discretization}\label{sec:computational-model}
We consider the nonlinear viscoelastic wave equation
\begin{equation}\label{eq:main-pde}
\begin{cases}
 u_{tt}-c^2(x)\Delta u-d(x,t)(\mathcal M*\Delta u_t)=\eta(x,t)(u^2)_{tt},
 &(x,t)\in\mathbb R^n\times(0,T),\\
 u(x,0)=f(x),\qquad u_t(x,0)=0,&x\in\mathbb R^n,
\end{cases}
\end{equation}
where $1\le n\le3$, $c>0$ is the acoustic speed, $d>0$ is the attenuation coefficient, and $\eta$ denotes the nonlinearity coefficient. The initial pressure $f$ is supported inside a bounded observation region $\Omega$. The observation operator is $\mathcal Cu=u|_{\partial\Omega}$, and the measured pressure is denoted by $g^\delta$. The surface $\partial\Omega$ is an interior observation manifold for the full-space evolution. We use the relaxation kernel $\mathcal M(t)=\kappa e^{-bt}$, $\kappa,b>0$, with convolution $(\mathcal M*v)(t)=\int_0^t\mathcal M(t-s)v(s)\,ds$. In the positive-inertia regime, the equation is equivalent to
\begin{equation}\label{eq:computational-quasilinear}
 (1-2\eta u)u_{tt}-c^2\Delta u-d(\mathcal M*\Delta u_t)=2\eta u_t^2.
\end{equation}
The continuous analysis assumes sufficiently regular solutions with positive inertia and establishes the sensitivity and optimality relations used in the computational reconstruction.

\subsection{Auxiliary memory formulation}
Introduce $v=u_t$ and the scalar memory variable
\begin{equation}\label{eq:memory}
 z(x,t)=\kappa\int_0^t e^{-b(t-s)}\Delta u_t(x,s)\,ds.
\end{equation}
Differentiation in time yields $z_t+bz=\kappa\Delta v$. Therefore, \eqref{eq:main-pde} is equivalent to
\begin{equation}\label{eq:state-system}
\begin{cases}
 u_t=v,\\
 v_t=(c^2\Delta u+dz+2\eta v^2)/(1-2\eta u),\\
 z_t=\kappa\Delta v-bz,
\end{cases}
\qquad (u,v,z)(0)=(f,0,0).
\end{equation}
The coefficient $d(x,t)$ remains outside the memory and spatial differential operators. Integrating the last equation recovers \eqref{eq:memory}, establishing the equivalence of the two formulations.

\subsection{Pressure and memory time stepping}
For the two-dimensional implementation, let $h=2/(n_h-1)$ be the mesh width on $\overline\Omega=[-1,1]^2$, and let $\Delta t=T/K$ with time levels $t_j=j\Delta t$, $0\le j\le K$. We extend the Cartesian grid beyond the observation square and impose homogeneous Dirichlet conditions at the outer computational boundary. The five-point Laplacian $L_h$ acts on the zero-boundary interior unknowns. The embedding $E_h$ extends the initial pressure by zero into the padded grid, and $C_h$ extracts the detector values. Write $u^j,z^j$ for the discrete pressure and memory. For $j\ge1$, the centered discretization of the original pressure equation reads
\begin{equation}\label{eq:fd-pressure}
 u^{j+1}-2u^j+u^{j-1}-\eta^j\big((u^{j+1})^2-2(u^j)^2+(u^{j-1})^2\big)
 =\Delta t^2(c^2L_hu^j+d^jz^j),
\end{equation}
with all products and squares interpreted componentwise. Let $A^j=1-2\eta^ju^j$, $e^j=u^{j-1}-u^j$ and $r^j=\Delta t^2(c^2L_hu^j+d^jz^j)$. The new pressure increment $\zeta^j=u^{j+1}-u^j$ solves
\[
 A^j\zeta^j-\eta^j(\zeta^j)^2=r^j-A^je^j+\eta^j(e^j)^2.
\]
For $B^j=r^j-A^je^j+\eta^j(e^j)^2$, the branch continuous at $\eta^j=0$ is evaluated as
\begin{equation}\label{eq:root}
 \zeta^j=\frac{2B^j}{A^j+\sqrt{(A^j)^2-4\eta^jB^j}}.
\end{equation}
This expression avoids cancellation when the nonlinear coefficient is small. The initial values are $u^0=E_h f$ and $z^0=0$. The zero-velocity condition is imposed using the centered even ghost value $u^{-1}=u^1$, which leads to \eqref{eq:root} at $j=0$ with $B^0=r^0/2$.

The memory update follows by integrating its evolution over $[t_j,t_{j+1}]$ and using the piecewise-linear pressure interpolant on that interval. In particular,
\begin{equation}\label{eq:memory-recursion}
 z^{j+1}=\rho z^j+\omega L_h(u^{j+1}-u^j),\qquad
 \rho=e^{-b\Delta t},\quad \omega=\frac{\kappa(1-\rho)}{b\Delta t}.
\end{equation}
The exponential kernel is integrated exactly against the piecewise-constant derivative of this interpolant. The recursive evaluation in \eqref{eq:memory-recursion} is equivalent to the full history sum and reduces the temporal cost of memory evaluation from $O(K^2)$ to $O(K)$ per spatial node. A discrete pressure trajectory defines the observation map $F_h(f)=(C_hu^j)_{j=0}^{K}$.

The scheme is implemented with a conservative time-step screening condition
\[
 \frac{\Delta t}{h}\sqrt{\frac{2(\max c^2+\kappa\max d)}{0.8}}<1,
\]
and checks of the discriminant and positive-inertia margin $1-2\eta^ju^j\ge0.8$. These safeguards specify the positive-inertia numerical branch used in the experiments.

\subsection{Consistency of the pressure--memory discretization}
\begin{prop}[Local consistency]\label{prop:consistency}
Let $u$ be a smooth solution on the padded computational region, with the prescribed homogeneous outer boundary values. Assume that its spatial derivatives through order four, the time derivatives of $u$ and $u^2$ through order four, and the time derivatives through order two of $\Delta u_t$ are bounded, with sufficient mixed regularity for the spatial truncation estimates. Write $I_h$ for restriction to the grid and $z=\mathcal M*\Delta u_t$. For $j\ge1$, substitution of $(I_hu(t_j),I_hz(t_j))$ into the pressure recurrence \eqref{eq:fd-pressure}, divided by $\Delta t^2$, gives a residual of order $O(h^2+\Delta t^2)$ at interior nodes. Substitution into \eqref{eq:memory-recursion} gives a one-step residual of order $O(\Delta t\,h^2+\Delta t^3)$. The first-step pressure value has a local initialization defect of order $O(\Delta t^2h^2+\Delta t^3)$ on a branch whose inertia is uniformly positive.
\end{prop}
\begin{proof}
The centered second differences of $u$ and $u^2$ approximate the corresponding second time derivatives with error $O(\Delta t^2)$. The five-point stencil approximates $\Delta u$ with error $O(h^2)$. Multiplying the latter errors by the bounded coefficients and using \eqref{eq:main-pde} proves the pressure residual estimate.

For the memory update, put $q(s)=I_h\Delta u_t(t_j+s)$ on $[0,\Delta t]$ and $K(s)=\exp[-b(\Delta t-s)]$. The exact memory increment is $\kappa\int_0^{\Delta t}K(s)q(s)\,ds$. The discrete update replaces $q$ by $L_h[I_hu(t_{j+1})-I_hu(t_j)]/\Delta t$, which differs from its interval average $\overline q$ by $O(h^2)$ using the mixed spatial regularity of $u_t$. Since $\int_0^{\Delta t}(q(s)-\overline q)\,ds=0$, the time quadrature error satisfies
\[
 \left\|\int_0^{\Delta t}K(s)(q(s)-\overline q)\,ds\right\|_\infty
 \le\int_0^{\Delta t}|K(s)-K(\Delta t/2)|\,\|q(s)-\overline q\|_\infty\,ds
 =O(\Delta t^3).
\]
The spatial replacement contributes $O(\Delta t h^2)$. Finally, $u_t(0)=0$ gives $u(\Delta t)=f+\tfrac12\Delta t^2u_{tt}(0)+O(\Delta t^3)$. The governing equation at zero time yields $(1-2\eta^0f)u_{tt}(0)=c^2\Delta f$. Substitution of the Taylor expansion into the first-step quadratic relation gives the stated defect, using the uniformly positive derivative of the quadratic on the selected branch.
\end{proof}
The proposition describes local consistency for smooth trajectories. The discretization of interfaces in the piecewise smooth test phantoms is assessed through the independent measurement-grid comparisons in Section~\ref{sec:numericalresult}.

\section{Adaptive entropy-weighted regularization}\label{sec:control}
\subsection{Regularized inverse problem}

We first formulate the continuous regularized inverse problem on the two-dimensional observation region $\Omega$. Let
\[
 \mathcal U=\{f\in H_0^1(\Omega):0\le f(x)\le 2\text{ a.e. in }\Omega\},
\]
and extend $f$ by zero outside $\Omega$ when solving \eqref{eq:main-pde}. For each admissible initial pressure $f$, let $u(f)$ denote the corresponding solution. The continuous boundary-data misfit is
\begin{equation}\label{eq:continuous-misfit}
 \Phi(f)=\frac{\gamma}{2}\int_0^T\int_{\partial\Omega}
 |\mathcal Cu(f)(x,t)-g^\delta(x,t)|^2\,dS(x)\,dt.
\end{equation}
Let $\boldsymbol w=(w_1,w_2)$ denote prescribed directional weight functions and $v_e$ a prescribed entropy weight function on $\Omega$, with values in $[w_{\min},1]$. For the entropy term, introduce a reference pixel area $A_*>0$, a reference pixel count $N_*>1$, and the smoothed amplitude density
\[
 a_f(x)=\sqrt{f(x)^2+\delta^2},\qquad
 q_f(x)=\frac{a_f(x)}{A_*\varepsilon_A+\int_\Omega a_f(y)\,dy},
\]
where $\delta,\varepsilon_A>0$. At this prescribed reference spatial scale, the weighted entropy is represented by
\begin{equation}\label{eq:continuous-entropy}
 \mathcal H^{\rm c}_{v_e}(f)
 =-\frac{1}{\log N_*}\int_\Omega
 v_e(x)q_f(x)\log\big(A_*q_f(x)+\varepsilon_p\big)\,dx,
 \qquad \varepsilon_p>0.
\end{equation}
The factor $A_*$ renders the density dimensionless inside the logarithm, and $\log N_*$ specifies the entropy normalization. The continuous objective with fixed profiles is
\begin{align}
 R^{\rm c}_{\boldsymbol w,v_e}(f)
 &=\frac{\alpha}{2}\int_\Omega |f(x)|^2\,dx
 +\beta\int_\Omega |f(x)|\,dx
 +\frac{\lambda_D}{2}\int_\Omega
 \sum_{r=1}^2 w_r(x)|\partial_{x_r}f(x)|^2\,dx
 +\lambda_E\mathcal H^{\rm c}_{v_e}(f),\label{eq:continuous-regularizer}\\
 J^{\rm c}_{\boldsymbol w,v_e}(f)
 &=\Phi(f)+R^{\rm c}_{\boldsymbol w,v_e}(f).
 \label{eq:continuous-cost}
\end{align}
The regularized inverse problem is to minimize \eqref{eq:continuous-cost} over $\mathcal U$, subject to \eqref{eq:main-pde}. The weight functions specify directional spatial smoothing and entropy weighting, respectively, and are held fixed in each optimization subproblem.

\medskip
\noindent\textbf{Discrete formulation.}
Let $N$ be the number of unknown interior pressure pixels, with all boundary pixels fixed at zero. Restricting the initial pressure to the grid gives a vector in $\mathcal U_h=[0,2]^N$. In the discrete formulation and subsequent analysis, we denote this vector by $f$ and write $\langle f,s\rangle_h=h^2 f^\top s$, $\|f\|_h^2=\langle f,f\rangle_h$. The boundary and time quadratures in \eqref{eq:continuous-misfit} yield
\begin{equation}\label{eq:misfit}
 \Phi_h(f)=\frac\gamma2 h\sum_{j=0}^K t_j^{\rm w}\|C_hu^j-g_j^\delta\|_2^2,
\end{equation}
where $t_j^{\rm w}$ are the trapezoidal time weights ($\Delta t$ in the interior and $\Delta t/2$ at the endpoints). Each detector corner is counted once. The amplitude and sparsity integrals are discretized by area-weighted sums over the interior pixels. Denote by $D$ the unscaled horizontal and vertical nearest-neighbor difference matrix on the observation grid, including edges joining interior pixels to fixed zero boundary pixels. Assign the directional spatial weights to the corresponding edges, collected in the vector $w$, and take the entropy weights at the interior pixels, collected in the vector $v_e$. For the entropy discretization, use $A_*=h^2$ and $N_*=N$ in \eqref{eq:continuous-entropy}. With interior-pixel quadrature, the cell masses $h^2q_f(x_i)$ are exactly the normalized amplitudes $p_i(f)$ defined in \eqref{eq:entropy-def}. Consequently, the quadrature of \eqref{eq:continuous-entropy} is the discrete entropy $\mathcal H_{v_e}(f)$ defined in \eqref{eq:entropy}. For frozen edge weights $w$ and pixel weights $v_e$, the discrete regularizer and objective are
\begin{align}
 R_{w,v_e,h}(f)&=\frac\alpha2\|f\|_h^2+\beta h^2\sum_{i=1}^N f_i
 +\frac{\lambda_D}{2}(Df)^\top W Df+\lambda_E\mathcal H_{v_e}(f),\label{eq:regularizer}\\
 J_{w,v_e}(f)&=\Phi_h(f)+R_{w,v_e,h}(f),\qquad W=\operatorname{diag}(w).
 \label{eq:discrete-cost}
\end{align}
The nonnegative pressure constraint permits the $L^1$ penalty to be expressed as a linear sum. In two dimensions the unscaled differences in \eqref{eq:regularizer} correspond to the usual area-weighted squared-gradient penalty, since the factor $h^2$ cancels the squared difference quotient's $h^{-2}$. The parameters $\alpha,\beta,\lambda_D,\lambda_E$ are nonnegative, with $\alpha>0$ in the experiments. The entropy normalization is tied to the chosen reference spatial scale, which is the reconstruction grid in the discrete problem. All optimization and convergence results below concern this discrete functional at fixed grid resolution.

\subsection{Adaptive spatial and entropy weights}
For each nearest-neighbor edge $(i,l)$, construct the weight from a guide pressure $f^k$ by
\begin{equation}\label{eq:adaptive-weights}
 w_{il}^k=w_{\min}+(1-w_{\min})\exp\left(-\frac{(f_i^k-f_l^k)^2}{2\sigma_h^2}\right),
 \qquad \sigma_h=\sigma_0 h.
\end{equation}
The guide is extended by zero on the observation boundary. The floor $w_{\min}>0$ maintains a positive spatial penalty across all edges. Small intensity gaps retain larger weights; across sharp transitions the spatial penalty is reduced. The bandwidth $\sigma_h$ is proportional to $h$ so that the exponential depends on the corresponding difference quotient. The entropy weights are the arithmetic means of incident edge weights,
\begin{equation}\label{eq:entropy-weights}
 v_{e,i}^k=\frac{1}{|\mathcal N(i)|}\sum_{l\in\mathcal N(i)}w_{il}^k,
\end{equation}
where $\mathcal N(i)$ denotes the nearest neighbors on the grid. These two profiles remain fixed during a Hamiltonian subproblem and its acceptance test; the guide is refreshed after a prescribed number of accepted outer iterations. With the zero initialization, all edge and entropy weights initially equal one. As the pressure develops nonzero spatial structure, the weight refreshes progressively reduce the strength of smoothing across intensity transitions.

For an interior pixel $i$, let
\begin{equation}\label{eq:entropy-def}
 a_i(f)=(f_i^2+\delta^2)^{1/2},\qquad S(f)=\varepsilon_A+\sum_{l=1}^N a_l(f),\qquad p_i(f)=\frac{a_i(f)}{S(f)}.
\end{equation}
Here $\delta,\varepsilon_A>0$ keep the normalized amplitudes smooth, including at zero pressure. The weighted, normalized Shannon-type entropy is
\begin{equation}\label{eq:entropy}
 \mathcal H_{v_e}(f)=-\frac{1}{\log N}\sum_{i=1}^Nv_{e,i}p_i(f)\log(p_i(f)+\varepsilon_p),
 \qquad \varepsilon_p>0.
\end{equation}
The denominator includes every admissible pixel, including those with zero pressure. The small denominator offset makes $\sum_i p_i$ slightly less than one. The positive entropy penalty favors concentrated pressure distributions; it is coupled to the data-fit and spatial penalties to control both amplitude and spatial variation. The factor $1/\log N$ normalizes the usual uniform-distribution entropy scale across grid sizes. In the ideal unweighted, unsmoothed case, the entropy is zero for a distribution supported on a single pixel and one for a uniform distribution. The positive smoothing parameters and the spatially varying weights modify these limiting values. Entropy minimization favors concentration; the boundary misfit and spatial difference penalty balance this effect with fidelity and spatial coherence in extended pressure regions.

\begin{lem}[Entropy derivative]\label{lem:entropy}
For fixed weights and $N>1$, $\mathcal H_{v_e}$ is smooth. With
\[
 B_i=-v_{e,i}\left[\log(p_i+\varepsilon_p)+\frac{p_i}{p_i+\varepsilon_p}\right],
\]
its area-weighted gradient is
\begin{equation}\label{eq:entropy-gradient}
 (\nabla_h\mathcal H_{v_e}(f))_i=\frac{1}{h^2\log N}\frac{f_i}{a_iS}
 \left(B_i-\sum_{l=1}^Np_lB_l\right).
\end{equation}
\end{lem}
\begin{proof}
All $a_i$, $S$ and logarithm arguments are strictly positive. Differentiating \eqref{eq:entropy-def} gives $\partial p_l/\partial f_i=(\delta_{il}-p_l)f_i/(Sa_i)$, where $\delta_{il}$ is the Kronecker symbol. Applying the chain rule to \eqref{eq:entropy} gives the Euclidean derivative; dividing by $h^2$ yields \eqref{eq:entropy-gradient}.
\end{proof}
The denominator correction in \eqref{eq:entropy-gradient} arises because a change in one amplitude changes the normalized pressure at every pixel. The derivative incorporates this dependence through the normalization correction, giving a nonlocal entropy functional even for fixed weights. The remaining derivative is
\begin{equation}\label{eq:reg-gradient}
 \nabla_h R_{w,v_e,h}(f)=\alpha f+\beta\mathbf 1+\frac{\lambda_D}{h^2}D^\top WDf+\lambda_E\nabla_h\mathcal H_{v_e}(f).
\end{equation}
All derivatives here are taken in the supported control variables, using the linear extension of the nonnegative $L^1$ term.

\begin{prop}[Existence on the discrete admissible set]\label{th:existence}
If $F_h$ is continuous on $\mathcal U_h$, then for every fixed pair of weight profiles the functional \eqref{eq:discrete-cost} admits a global minimizer on $\mathcal U_h$.
\end{prop}
\begin{proof}
The observation misfit and all terms in the regularizer are continuous on the compact nonempty box $\mathcal U_h$. The conclusion follows from the extreme-value theorem.
\end{proof}
This statement applies to a fixed spatial and temporal discretization for which the forward map is defined on the admissible set. In the implementation, inadmissible forward trials are rejected if the positive-inertia or real-root conditions fail.

\subsection{Uniform bounds and the spatial majorizer}
Write $\Theta=[w_{\min},1]^{m+N}$, where $m$ is the number of spatial edges and $N$ is the number of free pixels. For the analysis we allow all profiles $\theta=(w,v_e)\in\Theta$ and denote by $\theta(f)$ the particular profiles obtained from the guide $f$ by \eqref{eq:adaptive-weights}--\eqref{eq:entropy-weights}. All constants below refer to a fixed spatial grid.

\begin{prop}[Regularity and profile dependence]\label{prop:regularity}
Let $N>1$, $\delta,\varepsilon_A,\varepsilon_p>0$ and $0<w_{\min}\le1$. Define
\[
 S_*=N\delta+\varepsilon_A,\qquad
 B_*=1+\max\{|\log\varepsilon_p|,|\log(1+\varepsilon_p)|\}.
\]
Then $|\mathcal H_{v_e}(f)|\le B_*/\log N$, and
\[
 \|\nabla_h\mathcal H_{v_e}(f)\|_h\le
 \frac{2B_*\sqrt N}{h\,S_*\log N}.
\]
There exist finite constants $L_R,C_0,C_1$, uniform in $\theta\in\Theta$, such that for $f,s\in\mathcal U_h$ and $\theta,\widetilde\theta\in\Theta$,
\begin{align}
 \|\nabla_h R_\theta(f)-\nabla_h R_\theta(s)\|_h&\le L_R\|f-s\|_h,\label{eq:reg-lip}\\
 |R_\theta(f)-R_{\widetilde\theta}(f)|&\le C_0\|\theta-\widetilde\theta\|_\infty,\label{eq:reg-profile}\\
 \|\nabla_hR_\theta(f)-\nabla_hR_{\widetilde\theta}(f)\|_h&\le C_1\|\theta-\widetilde\theta\|_\infty.\label{eq:reg-grad-profile}
\end{align}
The guide map $\theta(f)$ is Lipschitz on $\mathcal U_h$, with
\begin{equation}\label{eq:guide-lip}
 \|\theta(f)-\theta(s)\|_\infty\le
 \frac{\sqrt2(1-w_{\min})}{h\sigma_h\sqrt e}\|f-s\|_h.
\end{equation}
\end{prop}
\begin{proof}
Since $S\ge S_*$, $0<p_i<1$, and $\sum_i p_i\le1$, the value bound follows directly from \eqref{eq:entropy}. The quantities $B_i$ in Lemma~\ref{lem:entropy} satisfy $|B_i|\le B_*$, and $|f_i|/a_i\le1$. Thus each component of the area-weighted gradient has magnitude bounded by $2B_*/(h^2S_*\log N)$. Summation with the grid quadrature gives the gradient bound.

The regularizer extends smoothly to an open neighborhood of the box using the linear expression for the nonnegative sparsity penalty. Its second derivative is jointly continuous in $(f,\theta)$, and compactness yields a uniform operator norm bound $L_R$. Integrating along a line segment gives \eqref{eq:reg-lip}. For the profile bounds, linearity in the weights and $\sum_i p_i\le1$ give
\[
 C_0=\frac{\lambda_D}{2}\sup_{f\in\mathcal U_h}\|Df\|_2^2
 +\frac{\lambda_E B_*}{\log N}.
\]
In \eqref{eq:entropy-gradient} the change of each $B_i$ is at most $B_*\|\theta-\widetilde\theta\|_\infty$. Combining this estimate with \eqref{eq:reg-gradient} proves \eqref{eq:reg-grad-profile} with, for example,
\[
 C_1=\frac{\lambda_D}{h}\|D\|_{2\to2}\sup_{f\in\mathcal U_h}\|Df\|_2
 +\frac{2\lambda_E B_*\sqrt N}{hS_*\log N}.
\]
Finally, the derivative of the scalar Gaussian gap weight has absolute value at most $(1-w_{\min})/(\sigma_h\sqrt e)$. The difference of two guide gaps is bounded by $\sqrt2\|f-s\|_2$; for edges meeting fixed boundary nodes the same bound holds. Averaging incident edge weights preserves the maximum-norm estimate. This proves \eqref{eq:guide-lip}.
\end{proof}

The positive weight floor also yields
\[
 \frac{\lambda_D}{2}(Df)^\top WDf\ge\frac{\lambda_Dw_{\min}}{2}\|Df\|_2^2.
\]
The adaptive quadratic spatial penalty has a further variational interpretation. Define the edge-preserving functional
\begin{equation}\label{eq:robust-spatial}
 \mathcal D_h(f)=\frac{\lambda_D}{2}\sum_{e=1}^m \varphi_h((Df)_e^2),\quad
 \varphi_h(t)=w_{\min}t+2\sigma_h^2(1-w_{\min})(1-e^{-t/(2\sigma_h^2)}),\quad t\ge0.
\end{equation}
Its scalar derivative $\varphi_h'(t)=w_{\min}+(1-w_{\min})e^{-t/(2\sigma_h^2)}$ is precisely the Gaussian edge weight at squared gap $t$. The concavity of $\varphi_h$ provides the tangent inequality
\begin{equation}\label{eq:majorizer}
 \mathcal D_h(s)\le \mathcal D_h(f)+\frac{\lambda_D}{2}
 \left[(Ds)^\top W(f)Ds-(Df)^\top W(f)Df\right].
\end{equation}
Equality holds at $s=f$. Thus the frozen spatial quadratic provides a touching majorizer of a smooth edge-preserving energy up to an additive constant. This structure is useful for analyzing the full periodic refresh cycle of AE-SQH. The entropy weights enter the same cycle through the normalized pressure amplitudes.

\section{Optimal control and adjoint analysis}\label{sec:adjoints}
\subsection{Pontryagin optimality condition and continuous adjoint}
The initial pressure enters the state system \eqref{eq:state-system} through its initial condition. To identify the corresponding adjoint, consider the continuous boundary misfit \eqref{eq:continuous-misfit}. With the maximum convention of the Pontryagin maximum principle (PMP), introduce costates $P=(P_1,P_2,P_3)$ and write $a=1-2\eta u$, $B=c^2\Delta u+dz+2\eta v^2$. The dynamical Hamiltonian is
\begin{equation}\label{eq:dynamical-hamiltonian}
 \mathscr H(u,v,z,P,t)=\int_{\mathbb R^n}\left(P_1v+P_2\frac{B}{a}+P_3(\kappa\Delta v-bz)\right)dx
 -\frac\gamma2\|\mathcal Cu-g^\delta\|_{L^2(\partial\Omega)}^2.
\end{equation}
The formal relations $-P_t=\delta_{(u,v,z)}\mathscr H$ give
\begin{equation}\label{eq:adjoint}
\begin{aligned}
 -P_{1,t}&=\Delta(c^2P_2/a)+2\eta BP_2/a^2-\gamma\mathcal C^*(\mathcal Cu-g^\delta),\\
 -P_{2,t}&=P_1+4\eta vP_2/a+\kappa\Delta P_3,\\
 -P_{3,t}&=dP_2/a-bP_3,
\end{aligned}
\qquad P(T)=0.
\end{equation}
The trace adjoint $\mathcal C^*$ acts as a surface distribution. The equations are interpreted formally or in a suitable weak setting, with the regularity needed for the integration by parts. In particular, the spatial derivative in the first costate equation acts on the product $c^2P_2/a$.

For a variation of the initial pressure in the direction $s$, the linearized state variation $Y$ satisfies $Y_t=\mathcal B'(u,v,z)Y$ and $Y(0)=(s,0,0)$, where $\mathcal B$ is the right-hand side of \eqref{eq:state-system}. The adjoint relations imply
\[
 \frac{d}{dt}\langle P,Y\rangle=\gamma\langle\mathcal Cu-g^\delta,\mathcal CY_1\rangle_{L^2(\partial\Omega)}.
\]
Integration and $P(T)=0$ yield $D\Phi(f)s=-\langle P_1(0),s\rangle$. Thus the control sensitivity is the negative initial costate. The analogous discrete identity, derived below, is $G_h(f)=\nabla_h\Phi_h(f)=-P_{1,h}(0)$, where $P_{1,h}(0)$ denotes the maximum-convention discrete initial costate in the area-weighted inner product.

The initial-control Hamiltonian for fixed regularization weights is the functional
\begin{equation}\label{eq:initial-hamiltonian}
 \mathscr H_0(s;P_{1,h})=\langle P_{1,h}(0),s\rangle_h-R_{w,v_e,h}(s).
\end{equation}
At a local minimizer $f^*$ the necessary first-order condition is
\begin{equation}\label{eq:pmp-vi}
 \langle -P_{1,h}^*(0)+\nabla_h R_{w,v_e,h}(f^*),s-f^*\rangle_h\ge0,
 \qquad s\in\mathcal U_h.
\end{equation}
The variational inequality characterizes first-order stationarity for the generally nonconvex entropy term. The SQH update uses quadratic augmentation to construct the Hamiltonian maximization subproblem.

\subsection{Consistent discrete adjoint}\label{subsec:discrete-adjoint}
The actual sensitivity is obtained by differentiating \eqref{eq:fd-pressure}--\eqref{eq:memory-recursion}. Write $A_j^r=1-2\eta^j u^r$ and let $\dot u^j,\dot z^j$ denote variations. For $j\ge1$ the tangent equations are
\begin{align}
 A_j^{j+1}\dot u^{j+1}&=2A_j^j\dot u^j-A_j^{j-1}\dot u^{j-1}
 +\Delta t^2(c^2L_h\dot u^j+d^j\dot z^j),\label{eq:tangent}\\
 \dot z^{j+1}&=\rho\dot z^j+\omega L_h(\dot u^{j+1}-\dot u^j).\label{eq:tangent-memory}
\end{align}
At the first step the corresponding relation is $A_0^1\dot u^1=A_0^0\dot u^0+(\Delta t^2/2)c^2L_h\dot u^0$, with $\dot z^0=0$. These equations follow directly from implicit differentiation of the quadratic pressure update and are equivalent to differentiation of the selected root.

Let $r_j=\gamma h t_j^{\rm w} C_h^\top(C_hu^j-g_j^\delta)$ be the Euclidean observation sensitivity on the padded interior grid. For the reverse recursion, $(B_p,B_c,B_z)$ denote the cotangents of the preceding pressure, current pressure, and memory at the output of a time step. Initialize $(B_p,B_c,B_z)=(0,r_K,0)$. For $j=K-1,\ldots,1$, set
\begin{equation}\label{eq:reverse-recursion}
\begin{aligned}
 \ell&=\omega L_hB_z,\qquad q=(B_c+\ell)/A_j^{j+1},\\
 B_p^{\rm new}&=-A_j^{j-1}q,\\
 B_c^{\rm new}&=B_p-\ell+2A_j^jq+\Delta t^2 L_h(c^2q)+r_j,\\
 B_z^{\rm new}&=\rho B_z+\Delta t^2d^jq.
\end{aligned}
\end{equation}
Replace the cotangents by the new ones after each step. These equations use the symmetry of $L_h$ on the padded zero-boundary interior and the transpose of the coefficient multipliers; boundary cotangents are set to zero. At $j=0$, let $\ell=\omega L_hB_z$ and $q=(B_c+\ell)/A_0^1$. The initial sensitivity is
\begin{equation}\label{eq:adjoint-gradient}
 G_h(f)=h^{-2}E_h^\top\big(B_p-\ell+A_0^0q+\tfrac12\Delta t^2L_h(c^2q)+r_0\big).
\end{equation}
To see the reverse recursion explicitly, let $\langle\cdot,\cdot\rangle_2$ denote the Euclidean pairing on the padded grid. The contribution of the output cotangents at step $j$ is
\begin{align*}
 &\langle B_p,\dot u^j\rangle_2+\langle B_c,\dot u^{j+1}\rangle_2+\langle B_z,\dot z^{j+1}\rangle_2\\
 &\quad=\langle B_p-\ell,\dot u^j\rangle_2+\langle B_c+\ell,\dot u^{j+1}\rangle_2+\rho\langle B_z,\dot z^j\rangle_2\\
 &\quad=\langle -A_j^{j-1}q,\dot u^{j-1}\rangle_2
 +\langle B_p-\ell+2A_j^jq+\Delta t^2L_h(c^2q),\dot u^j\rangle_2\\
 &\qquad\quad+\langle\rho B_z+\Delta t^2d^jq,\dot z^j\rangle_2.
\end{align*}
Here the first equality uses \eqref{eq:tangent-memory} and the symmetry of $L_h$, and the second uses \eqref{eq:tangent}. Adding the derivative $\langle r_j,\dot u^j\rangle_2$ of the observation term gives precisely \eqref{eq:reverse-recursion}. At the first step, the same pairing is evaluated using the first-step tangent relation and $\dot z^0=0$, and then $\dot u^0=E_h\dot f$. This gives \eqref{eq:adjoint-gradient}. The factor $h^{-2}$ converts the Euclidean derivative into the area-weighted gradient. This adjoint accounts for the actual pressure update, memory recurrence and discrete observation quadrature. The regularization weights are held fixed during this computation.

The reverse traversal can use checkpointing: store the preceding pressure, current pressure and memory at the beginning of each block of time steps, replay the block during the adjoint pass, and discard it after its sensitivities have been accumulated. For a block length of order $\sqrt K$, the history storage is reduced from $O(K)$ to $O(\sqrt K)$ spatial arrays, at the cost of an extra forward traversal. The discrete equations are unchanged.

\section{Sequential quadratic Hamiltonian reconstruction}\label{sec:algorithm}
At outer iteration $k$, write $R_k=R_{w^k,v_e^k}$ and $J_k=\Phi_h+R_k$. The augmented initial-control Hamiltonian is
\begin{equation}\label{eq:augmented-Hamiltonian}
 \mathscr H_{\epsilon_k}^{k}(s)=\langle -G_h(f^k),s\rangle_h-R_k(s)-\epsilon_k\|s-f^k\|_h^2,
 \qquad s\in\mathcal U_h.
\end{equation}
Equivalently, maximize \eqref{eq:augmented-Hamiltonian} by minimizing the coupled surrogate
\begin{equation}\label{eq:surrogate}
 S_k(s)=\langle G_h(f^k),s-f^k\rangle_h+R_k(s)-R_k(f^k)+\epsilon_k\|s-f^k\|_h^2.
\end{equation}
The subproblem uses the linearized data misfit and evaluates the spatial and entropy penalties at the trial pressure $s$. The derivative of the surrogate is $G_h(f^k)+\nabla_hR_k(s)+2\epsilon_k(s-f^k)$. We use the bound-constrained limited-memory BFGS method (L-BFGS-B) \cite{Byrd1995LBFGSB} for the inner minimization. The pointwise update
\begin{equation}\label{eq:pointwise-update}
 s_0=P_{\mathcal U_h}\left(\frac{2\epsilon_k f^k-G_h(f^k)-\nabla_h Q_k(f^k)-\beta\mathbf1}{\alpha+2\epsilon_k}\right),
 \qquad Q_k=R_k-\tfrac\alpha2\|\cdot\|_h^2-\beta h^2\mathbf1^\top(\cdot),
\end{equation}
provides an initial trial for this inner solver; it is replaced by $f^k$ if $S_k(s_0)>0$. In the absence of the spatial and entropy penalties, \eqref{eq:pointwise-update} is the exact maximizer of the standard augmented Hamiltonian. For AE-SQH, the inner solver uses the complete functional \eqref{eq:surrogate}.

Let $P_{\mathcal U_h}$ denote box projection, and define the projected residual $\mathfrak r(s;H)=\|s-P_{\mathcal U_h}(s-\nabla_h H(s))\|_h$ for any smooth functional $H$. For a coupled trial $s$ the implementation checks the surrogate value and projected residual,
\begin{equation}\label{eq:inner-accept}
 S_k(s)\le0,\qquad \mathfrak r(s;S_k)\le \max(10^{-9},0.1\|s-f^k\|_h).
\end{equation}
The forward problem is then solved at $s$, and the step is accepted if
\begin{equation}\label{eq:SQH-decrease}
 J_k(s)\le J_k(f^k)-\xi\|s-f^k\|_h^2,
\end{equation}
up to a numerical objective tolerance. The weights are frozen throughout this test. If either check fails or the forward step leaves the admissible numerical branch, the augmentation parameter is increased and the subproblem is solved again.

\begin{center}
\begin{minipage}{0.97\textwidth}
\hrule\vspace{0.45em}
\textbf{Algorithm 1. Adaptive entropy-weighted SQH}\par\smallskip
\textit{Input:} measured pressure $g^\delta$, discretized coefficients, regularization parameters, weight refresh interval $m_r$, outer iteration budget $K_o$.\par
\begin{enumerate}[leftmargin=2em,itemsep=2pt,topsep=3pt]
\item Set $f^0=0$, $\epsilon_0=1$, and compute the initial edge and entropy weights from \eqref{eq:adaptive-weights}--\eqref{eq:entropy-weights}.
\item For $k=0,\ldots,K_o-1$, refresh the profiles using $f^k$ when $k>0$ is a multiple of $m_r$. Compute $\Phi_h(f^k)$ and $G_h(f^k)$ by the forward and discrete adjoint solvers.
\item Obtain a trial $s$ by approximately minimizing \eqref{eq:surrogate} with fixed weights and box constraints.
\item Check \eqref{eq:inner-accept} and \eqref{eq:SQH-decrease}. On rejection multiply $\epsilon_k$ by $1.1$ and repeat the subproblem (at most 300 attempts). On acceptance set $f^{k+1}=s$ and $\epsilon_{k+1}=\max(10^{-8},0.9\epsilon_k)$.
\item Evaluate the accepted squared update $q_{k+1}=\|f^{k+1}-f^k\|_h^2$. Terminate according to \eqref{eq:practical-stop}, or return the last accepted iterate if the iteration budget is exhausted.
\end{enumerate}
\textit{Output:} last accepted reconstruction and termination status.\par\vspace{0.4em}\hrule
\end{minipage}
\end{center}
The inner solver uses at most 200 iterations and analytic derivatives, with projected-gradient tolerance $10^{-9}$ and relative function tolerance $10^{-15}$. In \eqref{eq:SQH-decrease}, $\xi=10^{-9}$ and the numerical objective tolerance is $10^{-14}$. Acceptance and termination depend exclusively on the computed objective and pressure iterates. For fixed weights (including standard SQH), the original SQH termination rule is $q_j<\tau_{\rm step}$, with $\tau_{\rm step}=10^{-5}$. For periodic adaptive weights we require small updates on both sides of a weight refresh. Specifically, when the weights are refreshed after every $m_r$ accepted steps, the stopping rule is
\begin{equation}\label{eq:practical-stop}
 j>1,\qquad j-1\equiv 0\pmod{m_r},\qquad
 \max(q_{j-1},q_j)<\tau_{\rm step}.
\end{equation}
Here $j$ is the number of accepted steps, and the $j$th update uses the refreshed profiles. Rejected trials are excluded. We retain the latest accepted pressure, and record the frozen- and refreshed-weight projected residuals as diagnostics. The finite update tolerance defines practical termination; the projected residual quantifies first-order stationarity.

\section{Convergence analysis}\label{sec:convergence}
\subsection{Sufficient decrease and stationarity}
Assume that $F_h$ is defined on an open neighborhood of the admissible box and that the reduced misfit is continuously differentiable with Lipschitz area-weighted gradient:
\begin{equation}\label{eq:Lipschitz-gradient}
 \|G_h(f)-G_h(s)\|_h\le L_{\Phi,h}\|f-s\|_h,\qquad f,s\in\mathcal U_h.
\end{equation}
At a fixed grid, the pressure recurrence is a smooth composition on any neighborhood with uniformly positive discriminants and nonvanishing root denominators. In particular, if these conditions hold on a neighborhood of the entire compact box, $G_h$ is Lipschitz there on the box. The following statements are conditional on \eqref{eq:Lipschitz-gradient} and concern the idealized accepted-step sequence, without finite numerical slack.

\begin{thm}[Sufficient decrease]\label{th:SQH}
Let \eqref{eq:Lipschitz-gradient} hold. For any frozen-weight surrogate trial $s\in\mathcal U_h$ satisfying $S_k(s)\le0$,
\begin{equation}\label{eq:descent-bound}
 J_k(s)-J_k(f^k)\le-(\epsilon_k-L_{\Phi,h}/2)\|s-f^k\|_h^2.
\end{equation}
In particular, $\epsilon_k\ge L_{\Phi,h}/2+\xi$ suffices for \eqref{eq:SQH-decrease}.
\end{thm}
\begin{proof}
Let $d_k=s-f^k$. By convexity of the admissible box, the segment $f^k+td_k$, $0\le t\le1$, lies in $\mathcal U_h$. The fundamental theorem of calculus and \eqref{eq:Lipschitz-gradient} give
\begin{align*}
 \Phi_h(s)-\Phi_h(f^k)-\langle G_h(f^k),d_k\rangle_h
 &=\int_0^1\langle G_h(f^k+td_k)-G_h(f^k),d_k\rangle_h\,dt\\
 &\le\int_0^1 L_{\Phi,h}t\|d_k\|_h^2\,dt
 =\tfrac12 L_{\Phi,h}\|d_k\|_h^2.
\end{align*}
Adding the exact regularizer difference and using \eqref{eq:surrogate}, we obtain
\begin{align*}
 J_k(s)-J_k(f^k)
 &\le\langle G_h(f^k),d_k\rangle_h+R_k(s)-R_k(f^k)+\tfrac12 L_{\Phi,h}\|d_k\|_h^2\\
 &=S_k(s)-(\epsilon_k-L_{\Phi,h}/2)\|d_k\|_h^2.
\end{align*}
Since $S_k(s)\le0$, the asserted inequality follows. The estimate holds for nonconvex entropy and nonlinear data misfit under the stated Lipschitz condition.
\end{proof}
For exact surrogate minimization, a minimizer exists by compactness and has $S_k(s)\le S_k(f^k)=0$. Its projected residual is zero by the first-order necessary condition on the box. Consequently, with exact arithmetic, a forward map defined on the full admissible box and unrestricted backtracking, repeatedly multiplying a positive augmentation parameter by a fixed factor greater than one leads to acceptance once $\epsilon_k\ge L_{\Phi,h}/2+\xi$. Moreover, for fixed weights the smooth regularizer has bounded Hessian on the compact box, so sufficiently large $\epsilon_k$ makes the surrogate strongly convex. For inexact minimization, the acceptance and residual conditions specify the required accuracy of the inner solution.

For exact subproblem minimization with a common Lipschitz constant $L_{\Phi,h}$, the geometric backtracking policy with increase factor $a>1$ and decrease factor in $(0,1)$ also provides a uniform upper bound on the accepted augmentation parameters. Indeed, writing $M=L_{\Phi,h}/2+\xi$, every trial with $\epsilon\ge M$ satisfies the descent test. If the initial trial parameter is below $M$, the first crossing of $M$ is below $aM$. If the initial trial parameter is above $M$, it is accepted directly. Induction therefore bounds all accepted parameters by $\max(\epsilon_0,aM,10^{-8})$. For the inexact solver, the uniform augmentation bound is an explicit hypothesis of the stationarity analysis.

\begin{thm}[Stationary accumulation points for frozen weights]\label{th:stationarity}
Assume \eqref{eq:Lipschitz-gradient}, fixed weights, and accepted updates satisfying \eqref{eq:SQH-decrease} with $\xi>0$. Suppose $\sup_k\epsilon_k<\infty$ and
\begin{equation}\label{eq:residual-condition}
 \mathfrak r(f^{k+1};S_k)\le C\|f^{k+1}-f^k\|_h+\tau_k,\qquad \tau_k\to0.
\end{equation}
Then $\sum_k\|f^{k+1}-f^k\|_h^2<\infty$, and every accumulation point satisfies \eqref{eq:pmp-vi} for the fixed weights.
\end{thm}
\begin{proof}
For fixed weights, write $J=J_k$. The accepted-step condition gives
\[
 \xi\sum_{k=0}^{m}\|f^{k+1}-f^k\|_h^2\le J(f^0)-J(f^{m+1})\le J(f^0)-\min_{s\in\mathcal U_h}J(s).
\]
Thus $J(f^k)$ converges and $d_k=f^{k+1}-f^k\to0$. The gradient of the frozen objective at the new iterate satisfies
\[
 \nabla_hJ(f^{k+1})-\nabla_h S_k(f^{k+1})
 =G_h(f^{k+1})-G_h(f^k)-2\epsilon_kd_k.
\]
By nonexpansiveness of projection in the area-weighted norm and the Lipschitz condition,
\[
 \mathfrak r(f^{k+1};J_k)\le\mathfrak r(f^{k+1};S_k)+(L_{\Phi,h}+2\epsilon_k)\|d_k\|_h\to0.
\]
Choose a convergent subsequence of $f^{k+1}$, which exists by compactness. Continuity of the objective derivative and projection implies zero projected residual at its limit, equivalent to the variational inequality \eqref{eq:pmp-vi}.
\end{proof}

\begin{cor}[Summably varying weights]\label{cor:adaptive}
Let $\theta_k=(w^k,v_e^k)$ be bounded profiles with $\sum_k\|\theta_{k+1}-\theta_k\|_\infty<\infty$. Under the assumptions of Theorem~\ref{th:stationarity} with the corresponding frozen objective at each iteration, the profiles converge to $\theta_\infty$, the squared steps are summable, and every accumulation point is stationary for $J_{\theta_\infty}$.
\end{cor}
\begin{proof}
The regularizer is linear in the profiles and its value and gradient are continuous in the profiles and pressure. Compactness gives $|J_{\theta_{k+1}}(s)-J_{\theta_k}(s)|\le C_0\|\theta_{k+1}-\theta_k\|_\infty$ uniformly in $s$. Consequently,
\[
 J_{\theta_{k+1}}(f^{k+1})\le J_{\theta_k}(f^k)-\xi\|d_k\|_h^2+C_0\|\theta_{k+1}-\theta_k\|_\infty.
\]
Define $e_k=C_0\|\theta_{k+1}-\theta_k\|_\infty$ and $E_k=\sum_{j=k}^\infty e_j$. Then
\[
 J_{\theta_{k+1}}(f^{k+1})+E_{k+1}\le J_{\theta_k}(f^k)+E_k-\xi\|d_k\|_h^2.
\]
The sequence $J_{\theta_k}(f^k)+E_k$ is bounded below and nonincreasing. Since $E_k\to0$, the sequence $J_{\theta_k}(f^k)$ converges, and summing the inequality gives $\sum_k\|d_k\|_h^2<\infty$. The summable changes also imply that the profiles are Cauchy, hence $\theta_k\to\theta_\infty$. The projected-residual estimate in Theorem~\ref{th:stationarity} applies to $J_{\theta_k}$ at $f^{k+1}$ and tends to zero. Along a convergent subsequence, continuity in both arguments gives zero residual for $J_{\theta_\infty}$ at the limit, proving the claimed variational inequality.
\end{proof}
At the $j$th refresh, summable variation can be enforced by setting $\theta_{\rm new}=\theta_{\rm old}+a_j(\widehat\theta_j-\theta_{\rm old})$, where $\widehat\theta_j$ denotes the new guide weights and $a_j=\min(1,B2^{-j}/\|\widehat\theta_j-\theta_{\rm old}\|_\infty)$ for $B>0$, with $a_j=1$ when the denominator is zero. Corollary~\ref{cor:adaptive} establishes stationarity for the objective associated with the limiting profiles. For the undamped periodic refreshes used in the experiments, Theorem~\ref{th:SQH} establishes descent within each frozen-weight update. The asymptotic results concern fixed spatial discretizations, exact sufficient decrease and vanishing residual error as specified in \eqref{eq:residual-condition}. The finite numerical runs use positive stopping tolerances and are assessed through accepted updates and projected residuals. In particular, the residual estimate in the proof of Theorem~\ref{th:stationarity} provides a quantitative interpretation of \eqref{eq:practical-stop}. For an accepted step $d_k$, the implemented inner residual condition implies
\[
 \mathfrak r(f^{k+1};J_k)\le 10^{-9}+(0.1+L_{\Phi,h}+2\epsilon_k)\|d_k\|_h.
\]
For freshly recomputed weights $\widehat\theta$, the right-hand side can be enlarged by $C_1\|\widehat\theta-\theta_k\|_\infty$, since the regularizer derivative is linear in the bounded profiles and the pressure lies in a compact set. The refreshed-weight residual is controlled jointly by the update norm, augmentation parameter and change in profiles. The summability condition of Corollary~\ref{cor:adaptive} provides the asymptotic stationarity guarantee for the limiting frozen objective, while the periodic-refresh implementation uses the finite termination criterion \eqref{eq:practical-stop}.

\subsection{Descent across periodic weight refreshes}
The majorization property \eqref{eq:majorizer} allows the spatial weight changes to be absorbed into an edge-preserving energy. To analyze periodic refreshes, let $k_j=jm_r$, $x_j=f^{k_j}$, and hold $\theta(x_j)$ fixed for $k_j\le k<k_{j+1}$. Set
\begin{align}
 \mathcal E_h(f)&=\Phi_h(f)+\tfrac\alpha2\|f\|_h^2+\beta h^2\mathbf1^\top f
 +\mathcal D_h(f)+\lambda_E\mathcal H_{v_e(f)}(f),\label{eq:composite-energy}\\
 \Delta_j^E&=\lambda_E\left[\mathcal H_{v_e(x_{j+1})}(x_{j+1})-
 \mathcal H_{v_e(x_j)}(x_{j+1})\right].\label{eq:entropy-drift}
\end{align}
Here $\Delta_j^E$ measures the change of entropy value due solely to the refresh at the end of a block. The optimization subproblem continues to use the frozen regularizer \eqref{eq:regularizer}.

\begin{thm}[Periodic-refresh energy estimate]\label{th:periodic}
Assume the Lipschitz condition \eqref{eq:Lipschitz-gradient} and the accepted-step decrease \eqref{eq:SQH-decrease} with a common $\xi>0$. For each complete refresh block,
\begin{equation}\label{eq:block-descent}
 \mathcal E_h(x_{j+1})-\mathcal E_h(x_j)
 \le -\xi\sum_{k=k_j}^{k_{j+1}-1}\|f^{k+1}-f^k\|_h^2+\Delta_j^E.
\end{equation}
In particular, for $M$ complete blocks,
\begin{equation}\label{eq:finite-drift}
 \xi\sum_{k=0}^{Mm_r-1}\|f^{k+1}-f^k\|_h^2
 \le \mathcal E_h(f^0)-\min_{\mathcal U_h}\mathcal E_h
 +\sum_{j=0}^{M-1}(\Delta_j^E)_+,
\end{equation}
where $a_+=\max(a,0)$. If $\sum_j(\Delta_j^E)_+<\infty$, $\sup_k\epsilon_k<\infty$, and \eqref{eq:residual-condition} holds, the squared steps are summable and every accumulation point $f^*$ satisfies the self-consistent frozen-weight condition
\begin{equation}\label{eq:selfconsistent}
 \big\langle G_h(f^*)+\nabla_h R_{\theta(f^*)}(f^*),s-f^*\big\rangle_h\ge0,
 \qquad s\in\mathcal U_h.
\end{equation}
\end{thm}
\begin{proof}
Summing the accepted decreases within a block, with $\theta_j=\theta(x_j)$, gives
\[
 J_{\theta_j}(x_{j+1})-J_{\theta_j}(x_j)
 \le-\xi\sum_{k=k_j}^{k_{j+1}-1}\|f^{k+1}-f^k\|_h^2.
\]
Apply \eqref{eq:majorizer} with $f=x_j$ and $s=x_{j+1}$. The remaining change of the entropy at $x_{j+1}$ is precisely \eqref{eq:entropy-drift}. Adding this change proves \eqref{eq:block-descent}. The energy is continuous on the compact box by Proposition~\ref{prop:regularity}; summation and its lower bound give \eqref{eq:finite-drift}.

Under the summability assumption, the finite-block bound implies $\sum_k\|f^{k+1}-f^k\|_h^2<\infty$. In particular, the steps tend to zero. The distance from any iterate in a block to its guide is bounded by the sum of at most $m_r$ step norms. Hence $\|f^{k+1}-x_j\|_h\to0$ uniformly over positions in a block as $j\to\infty$. Proposition~\ref{prop:regularity} then gives $\|\theta(f^{k+1})-\theta_j\|_\infty\to0$. By the projected-residual estimate from Theorem~\ref{th:stationarity} and \eqref{eq:reg-grad-profile},
\begin{align*}
 \mathfrak r(f^{k+1};J_{\theta(f^{k+1})})
 &\le \mathfrak r(f^{k+1};S_k)+(L_{\Phi,h}+2\epsilon_k)\|f^{k+1}-f^k\|_h\\
 &\quad+C_1\|\theta(f^{k+1})-\theta_j\|_\infty\longrightarrow0.
\end{align*}
Choose a convergent subsequence in the compact box and use continuity of the guide map, objective gradient with frozen profiles, and projection. This proves \eqref{eq:selfconsistent}.
\end{proof}

Theorem~\ref{th:periodic} identifies the entropy refresh as the additional energy variation in the periodic algorithm. When $\lambda_E=0$, this variation vanishes and the spatially adaptive scheme satisfies the blockwise descent estimate directly. For positive $\lambda_E$, \eqref{eq:finite-drift} holds for every finite sequence of complete blocks, and summability of the positive entropy drift gives the stated asymptotic result. Condition \eqref{eq:selfconsistent} differentiates the pressure functional at the limiting guide with its weights held fixed; the derivative of the composite energy \eqref{eq:composite-energy} also includes the dependence of the entropy weights on the guide. This distinction specifies the stationarity concept associated with the implemented Hamiltonian. The finite computations use the objective test and the refresh-aware accepted-step termination rule, with the projected residuals providing additional numerical diagnostics.

\subsection{Relative entropy-drift control and a block residual estimate}
The accepted objective decrease and the spatial majorization gap together quantify the amount of entropy variation that the periodic method can accommodate. For a complete block define
\begin{align}
 A_j&=J_{\theta(x_j)}(x_j)-J_{\theta(x_j)}(x_{j+1}),\\
 B_j&=\mathcal D_h(x_j)+\frac{\lambda_D}{2}
 \left[(Dx_{j+1})^\top W(x_j)Dx_{j+1}-(Dx_j)^\top W(x_j)Dx_j\right]
 -\mathcal D_h(x_{j+1}),\\
 Q_j&=\sum_{k=k_j}^{k_{j+1}-1}\|f^{k+1}-f^k\|_h^2.
\end{align}
By the accepted-step condition, $A_j\ge\xi Q_j$, and by \eqref{eq:majorizer}, $B_j\ge0$. Direct cancellation gives the exact balance
\begin{equation}\label{eq:exact-block}
 \mathcal E_h(x_j)-\mathcal E_h(x_{j+1})=A_j+B_j-\Delta_j^E.
\end{equation}

\begin{thm}[Relative entropy-drift criterion]\label{th:relative-drift}
Assume the hypotheses of Theorem~\ref{th:periodic} on accepted steps, bounded augmentation parameters and inner residuals. Suppose that there exist $0\le\rho<1$ and a nonnegative summable sequence $e_j$ such that
\begin{equation}\label{eq:relative-drift}
 (\Delta_j^E)_+\le\rho(A_j+B_j)+e_j.
\end{equation}
Then the block energies converge, $\sum_j(A_j+B_j)<\infty$, and every accumulation point satisfies \eqref{eq:selfconsistent}. If additionally $\sum_k\tau_k^2<\infty$, then for every $M\ge1$,
\begin{equation}\label{eq:block-rate}
 \min_{1\le j\le M}\mathfrak r(x_j;J_{\theta(x_j)})^2
 \le \frac{2K^2}{(1-\rho)\xi M}
 \left[\mathcal E_h(x_0)-\min_{\mathcal U_h}\mathcal E_h+\sum_{j=0}^{M-1}e_j\right]
 +\frac{2}{M}\sum_{j=0}^{M-1}\tau_{k_{j+1}-1}^2,
\end{equation}
where $K=C+L_{\Phi,h}+2\sup_k\epsilon_k+C_1L_\theta\sqrt{m_r}$ and $L_\theta$ is the guide Lipschitz constant in \eqref{eq:guide-lip}.
\end{thm}
\begin{proof}
From \eqref{eq:exact-block} and \eqref{eq:relative-drift},
\[
 \mathcal E_h(x_{j+1})\le\mathcal E_h(x_j)-(1-\rho)(A_j+B_j)+e_j.
\]
Adding the tail $\sum_{\ell=j+1}^\infty e_\ell$ to the left and $\sum_{\ell=j}^\infty e_\ell$ to the right produces a bounded, decreasing sequence, hence convergence of the block energies. Summation gives
\[
 (1-\rho)\sum_{j=0}^{M-1}(A_j+B_j)\le\mathcal E_h(x_0)-\min_{\mathcal U_h}\mathcal E_h+\sum_{j=0}^{M-1}e_j.
\]
Consequently $\sum_jQ_j<\infty$ and, using \eqref{eq:relative-drift}, $\sum_j(\Delta_j^E)_+<\infty$. The stationarity assertion follows from Theorem~\ref{th:periodic}.

For the residual bound set $k=k_{j+1}-1$. The projection estimate in Theorem~\ref{th:stationarity}, together with \eqref{eq:reg-grad-profile} and \eqref{eq:guide-lip}, gives
\begin{align*}
 \mathfrak r(x_{j+1};J_{\theta(x_{j+1})})
 &\le(C+L_{\Phi,h}+2\epsilon_k)\|f^{k+1}-f^k\|_h+\tau_k
 +C_1L_\theta\|x_{j+1}-x_j\|_h\\
 &\le K\sqrt{Q_j}+\tau_k,
\end{align*}
where the last inequality uses Cauchy--Schwarz on the $m_r$ steps in the block. Squaring, summing over the blocks, and bounding the minimum by the mean yields \eqref{eq:block-rate}.
\end{proof}

Condition \eqref{eq:relative-drift} expresses convergence in terms of quantities computable from each completed refresh block. In particular, $A_j$ is the sum of the accepted objective decreases. To evaluate $B_j$ using the frozen weights, let $q_e=(w_e-w_{\min})/(1-w_{\min})$ for $w_{\min}<1$. The tangent intercept of $\varphi_h$ is
\[
 \varphi_h(t_e)-w_et_e=2\sigma_h^2(1-w_{\min})(1-q_e+q_e\log q_e),\qquad t_e=(Dx_j)_e^2,
\]
with $0\log0=0$ by continuity. For $w_{\min}=1$ the spatial gap is identically zero. Thus the balance \eqref{eq:exact-block} is available directly from the current pressure, the frozen spatial and entropy profiles and the recorded objective decreases. The ratio $(\Delta_j^E)_+/(A_j+B_j)$ for positive denominator quantifies the relative entropy drift. The theorem supplies an additional sufficient condition for the periodic method; the asymptotic conclusion applies to sequences satisfying that condition. The practical stopping rule and the computed Hamiltonian update are unchanged.

\section{Numerical results}\label{sec:numericalresult}
\subsection{Physical scaling and coefficient calibration}
The observation domain is $\Omega=(-1,1)^2$ and $T=2$. The sound speed used in the computations is
\begin{equation}\label{eq:speed}
 c(x)=1+0.1\cos(2\pi x_1)\,\chi(r^2),\quad r^2=(x_1-0.5)^2+(x_2-0.5)^2,\qquad
 \chi(s)=\begin{cases} e^{1/(s-0.5)},&s<0.5,\\0,&s\ge0.5.\end{cases}
\end{equation}

We interpret this dimensionless region as a $4\times4\,\mathrm{cm}^2$ imaging square using reference length $L_0=0.02$ m, speed $c_0=1540$ m/s, density $\rho_0=1000$ kg/m$^3$, and pressure $P_0=10$ kPa. The dimensional variables are $X=L_0 x$, $t_{\rm phys}=L_0t/c_0$ and $p=P_0u$. The material law is a constant-density pressure model with a single hereditary relaxation. For comparison, the tissue parameters tabulated in \cite{GuJing2020Acoustics} give attenuation coefficients at 1 MHz of approximately $0.48$, $0.50$, $1.09$, and $1.57$ dB/cm for fat, liver, muscle, and connective tissue, respectively. The associated frequency exponents lie near $1.1$--$1.2$. We choose target attenuation levels $A_1=0.5,1,1.5$ dB/cm and exponent $y=1.1$ for calibration. These three values define representative synthetic tissue-inspired regimes.

For frozen coefficients, linearize \eqref{eq:main-pde} around zero and consider a harmonic wave proportional to $e^{i(kx_1-\omega t)}$ after the relaxation transient. The complex wave number satisfies
\begin{equation}\label{eq:calibration}
 k(\omega)=\frac{\omega}{\sqrt{c^2+d\kappa(-i\omega)/(b-i\omega)}},\qquad
 A(F)=\frac{20}{100L_0\log 10}\operatorname{Im}k\left(\frac{2\pi F L_0}{c_0}\right),
\end{equation}
where the root is chosen with nonnegative imaginary wave number for $F>0$, and $A$ is expressed in dB/cm. At $F_*=0.5$ MHz, set $\omega_*=2\pi F_*L_0/c_0$ and $b=\omega_*\sqrt{y/(2-y)}\simeq45.106$. The latter choice matches the local log--log slope of attenuation in the weak-relaxation approximation, since the imaginary wave number is proportional to $\omega^2 b/(b^2+\omega^2)$ to leading order in $d\kappa$. With $c=1$ and $\kappa=0.01$, solve $A(F_*)=A_1(F_*/10^6)^y$ for $d=d_0$ using the full dispersion relation. Table~\ref{tab:calibration} reports the result. The single-relaxation model matches the selected reference-frequency value and approximates the local frequency slope. Its full dispersion relation determines the attenuation at other frequencies, including the values at 1 MHz reported in the table.
\begin{table}[htbp]\centering
\begin{tabular}{rrrr}\toprule
$A_1$ (dB/cm)&$d_0$&$A(0.5\,\mathrm{MHz})$&$A(1\,\mathrm{MHz})$\\\midrule
0.5&0.53112&0.2333&0.3960\\
1.0&1.06608&0.4665&0.7901\\
1.5&1.60495&0.6998&1.1822\\\bottomrule
\end{tabular}
\caption{Dimensionless attenuation calibration at the reference sound speed. Actual attenuations are in dB/cm.}\label{tab:calibration}
\end{table}

For the pressure-form Westervelt nonlinearity, the coefficient of $(p^2)_{t_{\rm phys}t_{\rm phys}}$ is $\beta_{\rm ac}/(\rho_0 c_{\rm phys}^2)$ with $\beta_{\rm ac}=1+(B/A)/2$ \cite{GuJing2020Acoustics}. Measurements in \cite{LawFrizzellDunn1985} report $B/A$ near seven in several soft tissues and near eleven in fat. Nondimensionalization gives $\eta=\beta_{\rm ac}P_0/(\rho_0 c_0^2c(x)^2)$. At the reference speed, $B/A=7$ gives $\eta\simeq1.90\times10^{-5}$. The reference dimensionless pressure perturbation is $P_0/(\rho_0 c_0^2)\simeq4.22\times10^{-6}$, and the corresponding correction $2\eta u$ to the inertial coefficient in \eqref{eq:computational-quasilinear} is approximately $3.79\times10^{-5}$ at $u=1$. Thus the selected pressure scale characterizes weakly nonlinear acoustic propagation. The coefficients for Cases 1--3 are $d=d_0$ and $\eta=4.5P_0/(\rho_0 c_0^2 c^2)$. For Cases 4--5 define $\psi(x)=\cos(\pi x_1/2)\cos(\pi x_2/2)$ and use
\begin{equation}\label{eq:variable-coeff}
 d(x,t)=d_0[1+0.15\psi(x)\cos(\pi t/T)],\qquad
 \eta(x)=\frac{(4.5+\psi(x))P_0}{\rho_0 c_0^2c(x)^2}.
\end{equation}
The temporal modulation defines a prescribed synthetic variation of the attenuation profile. From \eqref{eq:speed}, $c(x)\ge 1-0.1e^{-2}$, and $|\psi(x)|\le1$. Consequently, for both coefficient laws,
\[
 0<\eta(x)\le\frac{5.5P_0}{\rho_0c_0^2(1-0.1e^{-2})^2}<2.39\times10^{-5}.
\]
The admissible initial-pressure box $0\le f\le2$ therefore gives $|2\eta f|<9.56\times10^{-5}$, or an initial inertial correction below $0.01\%$ of the unit coefficient. This is a local coefficient-scale estimate at the initial time; accumulated propagation effects depend additionally on the evolving pressure, its derivatives, the propagation distance and attenuation. The numerical forward and adjoint calculations retain the quadratic term throughout the evolution. The calibration represents local material behavior at the reference frequency within the single-relaxation constitutive model, while the weakly nonlinear scale specifies the physical regime of the reconstruction study.

\subsection{Independent data generation and reconstruction grids}
To separate the synthetic data from the inversion discretization, write $r_t=v-br$ and $z=\kappa\Delta r$. The independent simulator solves
\[
 u_t=v,\qquad v_t=\frac{c^2\Delta u+d\kappa\Delta r+2\eta v^2}{1-2\eta u},\qquad r_t=v-br,
\]
with $v(0)=r(0)=0$, using a fourth-order centered spatial Laplacian and classical fourth-order Runge--Kutta time integration. Its detector square contains $301\times301$ nodes, with padding at least $1.75$ on each side. The inversion uses the centered pressure update and recursive memory quadrature of Section~\ref{sec:computational-model} on a $150\times150$ grid with padding at least $1.25$. Both use $K=\lceil T/(0.49h)\rceil$ time intervals on their respective grids (613 and 305, respectively); the fine-grid measurements are interpolated in time and along the detector sides to the inversion grid. Each corner is counted once. The padded domains support the full-space propagation approximation with an interior detector surface. The distinct grids and numerical integrators separate data generation from inversion and avoid the identical-discretization inverse crime. The effect of measurement-grid resolution is quantified in Section~\ref{subsec:refinement}.

To specify the phantoms, let $D_{a,r}(x)=\mathbf1_{\{|x-a|<r\}}$ and $G_a(x)=\exp(-50|x-a|^2)$. Case 1 uses $G_{(-0.3,-0.4)}+D_{(0.2,-0.2),0.2}$; Cases 2 and 4 use $G_{(-0.5,-0.4)}+D_{(0.2,0.2),0.2}+D_{(0.5,-0.4),0.2}$. For Cases 3 and 5, define the elliptical indicator
\[
 \begin{aligned}
 E_{a,A,B,r,\vartheta}(x)&=\mathbf1_{\{A\xi_1^2+B\xi_2^2\le r^2\}},\\
 \xi_1&=(x_1-a_1)\cos\vartheta+(x_2-a_2)\sin\vartheta,\\
 \xi_2&=(x_1-a_1)\sin\vartheta-(x_2-a_2)\cos\vartheta.
 \end{aligned}
\]
The heart--lung phantom is
\[
 E_{(0.5,0),3,1,0.5,-\pi/7}+E_{(-0.6,0),3,1,0.4,\pi/7}
 +0.5E_{(-0.1,0.4),0.8,1,0.2,0}.
\]
The boundary pixels are set to zero. These three pressure geometries define five test cases through the two coefficient laws. Cases 2 and 4 share the three-object pressure, and Cases 3 and 5 share the heart--lung pressure; the second member of each pair uses the space--time-dependent attenuation law.

\subsection{Comparison and evaluation protocol}
The proposed method and standard SQH use zero initialization, identical measurements and common reconstruction-model coefficients within each comparison. The nominal coefficients are used except for the controlled model-error experiments of Section~\ref{subsec:additional}. Standard SQH sets $\lambda_D=\lambda_E=0$ and uses the same amplitude and sparsity penalties. The common parameters are $\gamma=100$, $\alpha=0.001$, $\beta=0.25$, $\sigma_h=4.44h$, $w_{\min}=0.05$, and $m_r=2$. The additional regularization strengths $\lambda_D$ and $\lambda_E$ are selected on the independent phantoms of Section~\ref{subsec:validation}. The test set comprises five cases at $A_1=0.5$ dB/cm and Cases 2 and 5 at $A_1=1.5$ dB/cm. The latter pair provides a matched attenuation comparison for both coefficient laws. The seven clean-data experiments use the same parameter configuration and the accepted-update stopping criterion of Algorithm 1. The noisy-data comparisons in Section~\ref{subsec:noisy} retain these numerical settings.

For TR, let $\tau=T-t$ and solve the lossless acoustic equation in the observation square,
\begin{equation}\label{eq:TR}
 \begin{cases}
 v_{\tau\tau}-c^2(x)\Delta v=0,&(x,\tau)\in\Omega\times(0,T),\\
 v|_{\partial\Omega}=g^\delta(x,T-\tau),\\
 v(x,0)=E_\Omega g^\delta(x,T),\qquad v_\tau(x,0)=0,
 \end{cases}
\end{equation}
where $E_\Omega$ is harmonic extension. The estimate is $v(\cdot,T)$. Centered differences and a discrete harmonic lift are used for the numerical solution. Time reversal uses the same recorded pressure as SQH and AE-SQH and the corresponding reconstruction-model sound speed. For partial observations, the boundary completion is specified in Section~\ref{subsec:additional}. The three methods are compared directly on the common reconstruction grid. SQH and AE-SQH share the nonlinear viscoelastic propagation operator and differ in the inclusion of the adaptive spatial and weighted entropy terms. Their comparison evaluates the combined adaptive regularization mechanism. The comparison with lossless time reversal evaluates the full model-based reconstruction framework, including attenuation, constraints and regularization. These experiments assess the reconstruction methods at the prescribed acoustic coefficients and pressure scale.

For images $I$ and $\widehat I$ on a common grid, we use
\[
 \mathrm{MSE}=\frac1{n_h^2}\sum_{i=1}^{n_h^2}(I_i-\widehat I_i)^2,
 \qquad \mathrm{PSNR}=10\log_{10}\left(\frac{1}{\mathrm{MSE}}\right).
\]
The peak intensity and SSIM dynamic range are fixed at one; the metrics use the original pressure amplitudes. The structural similarity index \cite{WangSSIM2004} is the spatial average of the local quantity
\[
 \frac{(2\mu_I\mu_{\widehat I}+C_1)(2\sigma_{I\widehat I}+C_2)}{(\mu_I^2+\mu_{\widehat I}^2+C_1)(\sigma_I^2+\sigma_{\widehat I}^2+C_2)},
 \qquad C_1=0.01^2,\quad C_2=0.03^2.
\]

We use a thirteen-pixel uniform SSIM window, corresponding approximately to the physical width of a seven-pixel window on a 75-point grid. All metrics are computed from the original reconstruction arrays on the common grid.

\subsection{Independent regularization parameter assessment}\label{subsec:validation}
\begin{figure}[htbp]\centering
\includegraphics[width=.82\textwidth]{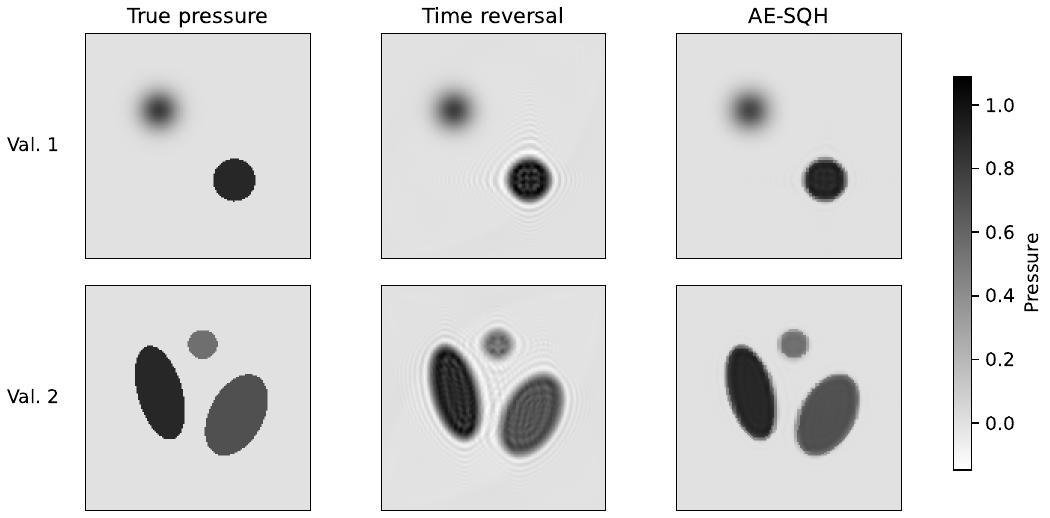}
\caption{Independent validation pressures and reconstructions for the selected parameters. The attenuation targets are $A_1=0.5$ and $1.5$ dB/cm in the first and second rows, respectively. Each panel uses the common pressure scale.}\label{fig:validation}
\end{figure}

Two additional phantoms, distinct from Cases 1--5, are used to assess the regularization parameters for the calibrated propagation model. Writing $D_{a,r}$ for the indicator of a disk with center $a$ and radius $r$, and $E_{a,r_1,r_2,\theta}$ for the indicator of an ellipse with center $a$, semiaxes $r_1,r_2$ and rotation $\theta$, the validation phantoms are
\begin{align*}
 f_{\mathrm{val},1}(x)&=0.8\exp[-35((x_1+0.35)^2+(x_2-0.32)^2)] +0.9D_{(0.32,-0.3),0.19}(x),\\
 f_{\mathrm{val},2}(x)&=0.9E_{(-0.34,0.05),0.20,0.43,0.27}(x)\\
 &\quad+0.7E_{(0.34,-0.15),0.24,0.39,-0.5}(x)+0.55D_{(0.04,0.48),0.13}(x).
\end{align*}
The pressures are capped at one and their boundary pixels are set to zero. Independent fine-grid measurements are generated at target attenuation levels $A_1=0.5$ and $1.5$ dB/cm, respectively, using the coefficient laws for Cases 2 and 5. The parameter candidates are $(\lambda_D,\lambda_E)=(0.03,0.01),(0.015,0.01),(0.03,0.03)$, with the other parameters fixed. The prescribed selection functional on each validation phantom is
\[
 S_{\rm val}=\frac12\frac{\mathrm{MSE}_{\rm AE-SQH}}{\mathrm{MSE}_{\rm TR}}+\frac12\frac{1-\mathrm{SSIM}_{\rm AE-SQH}}{1-\mathrm{SSIM}_{\rm TR}},
\]
where SSIM uses the thirteen-pixel window. All six candidate--phantom runs satisfy the accepted-update stopping rule. We rank the candidates by the mean of their two scores in Table~\ref{tab:validation-ranking}. The pair $(\lambda_D,\lambda_E)=(0.03,0.03)$ achieves the smallest mean score and is fixed for all test reconstructions. The reference pair $(0.03,0.01)$ gives closely comparable validation accuracy, and the reduced spatial penalty yields a higher mean score. This focused assessment selects the two additional regularization strengths with the amplitude, sparsity and bandwidth parameters held fixed.
\begin{table}[htbp]\centering\small
\begin{tabular}{ccrrr}\toprule
$\lambda_D$ & $\lambda_E$ & Mean MSE & Mean SSIM & Mean $S_{\rm val}$\\\midrule
.030 & .010 & 0.00245803 & 0.942959 & 0.491664\\
.015 & .010 & 0.00265574 & 0.926926 & 0.550541\\
.030 & .030 & 0.00245653 & 0.943529 & 0.489678\\
\bottomrule\end{tabular}
\caption{Independent regularization assessment using two validation phantoms. Each entry averages the two terminated reconstructions. The smallest mean validation score determines the selected parameter pair.}\label{tab:validation-ranking}
\end{table}
For the selected configuration, the low-attenuation Gaussian--disk and high-attenuation rotated-ellipses--disk validation images attain SSIM values of $0.96841$ and $0.91864$, after 55 and 87 accepted steps, respectively. Figure~\ref{fig:validation} illustrates their recovered structures. The mean MSE is $0.00245653$. Selection precedes the comparative test calculations, and the two validation images are distinct from the test pressures.
\FloatBarrier

\subsection{Reconstruction performance across the five low-attenuation cases}
\begin{figure}[p]\centering
\includegraphics[width=\textwidth,height=.84\textheight,keepaspectratio]{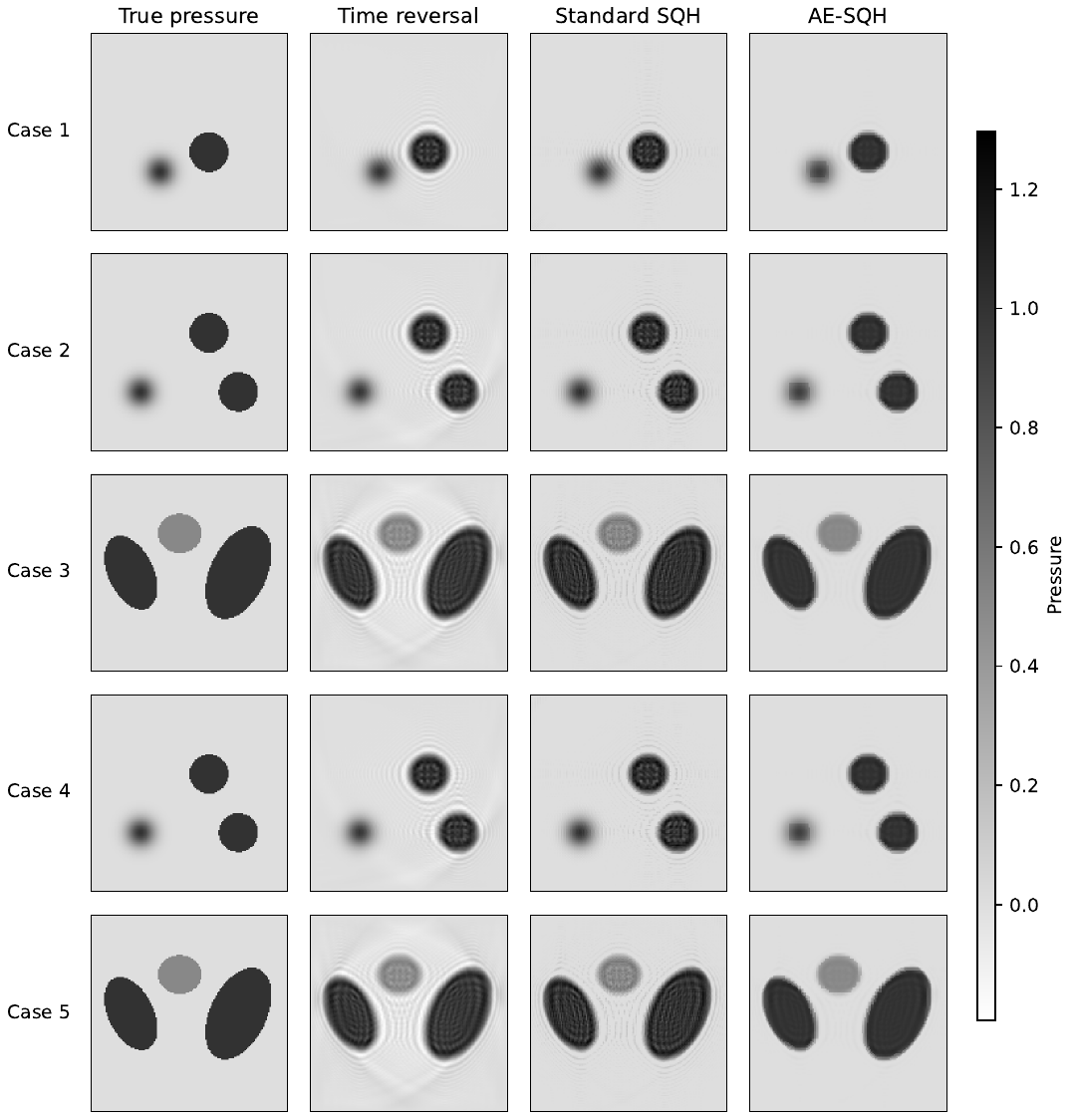}
\caption{Initial-pressure recovery for Cases 1--5 at $A_1=0.5$ dB/cm. Columns show the true pressure, time reversal, standard SQH, and AE-SQH. A common pressure scale is used throughout.}\label{fig:low}
\end{figure}

The five cases at $A_1=0.5$ dB/cm evaluate the recovery of smooth structures and sharp interfaces under both coefficient laws. Figure~\ref{fig:low} displays the true initial pressures and the three reconstructions. The time-reversal images recover the main support; the PDE-constrained reconstructions enhance pressure contrast. AE-SQH combines local spatial coherence with edge-sensitive weighting and amplitude concentration. The reconstructed disks and elliptical regions exhibit well-defined interfaces and more uniform interiors. Table~\ref{tab:accuracy} reports the MSE and SSIM for all matched conditions, and Table~\ref{tab:psnr} reports the PSNR. Over the five low-attenuation cases, the mean MSE decreases from $0.005567$ for time reversal and $0.004871$ for standard SQH to $0.004039$ for AE-SQH. Mean SSIM increases from $0.61425$ and $0.71750$ to $0.91513$, respectively. The paired cases with common pressures (Cases 2 and 4, and Cases 3 and 5) show comparable reconstruction quality under the constant and variable attenuation laws.
\begin{table}[htbp]\centering\small
\begin{tabular}{ccrrrrrr}\toprule
 & & \multicolumn{3}{c}{MSE ($\times10^{-3}$)} & \multicolumn{3}{c}{SSIM}\\
\cmidrule(lr){3-5}\cmidrule(lr){6-8}
$A_1$ & Case & TR & SQH & AE-SQH & TR & SQH & AE-SQH\\\midrule
0.5 & 1 & 2.1840 & 2.0138 & 1.7414 & 0.85256 & 0.86934 & 0.96903\\
0.5 & 2 & 4.3921 & 3.9590 & 3.4735 & 0.63880 & 0.75174 & 0.93100\\
0.5 & 3 & 8.4282 & 7.2173 & 5.7634 & 0.47019 & 0.60621 & 0.87167\\
0.5 & 4 & 4.3964 & 3.9548 & 3.4862 & 0.63915 & 0.75299 & 0.93129\\
0.5 & 5 & 8.4339 & 7.2100 & 5.7305 & 0.47056 & 0.60724 & 0.87264\\
1.5 & 2 & 4.6329 & 3.8038 & 3.3250 & 0.64853 & 0.79833 & 0.94573\\
1.5 & 5 & 8.8449 & 6.9044 & 5.4198 & 0.49030 & 0.65569 & 0.90098\\
\midrule
\multicolumn{2}{c}{Mean} & 5.9018 & 5.0090 & 4.1343 & 0.60144 & 0.72022 & 0.91748\\\bottomrule
\end{tabular}
\caption{Reconstruction accuracy across the seven matched conditions. $A_1$ is the target tissue attenuation coefficient in dB/cm at 1 MHz; SSIM uses the thirteen-pixel window. The final row is the arithmetic mean across these conditions.}\label{tab:accuracy}
\end{table}
\begin{table}[htbp]\centering\small
\begin{tabular}{ccrrr}\toprule
$A_1$ & Case & TR & SQH & AE-SQH\\\midrule
0.5 & 1 & 26.61 & 26.96 & 27.59\\
0.5 & 2 & 23.57 & 24.02 & 24.59\\
0.5 & 3 & 20.74 & 21.42 & 22.39\\
0.5 & 4 & 23.57 & 24.03 & 24.58\\
0.5 & 5 & 20.74 & 21.42 & 22.42\\
1.5 & 2 & 23.34 & 24.20 & 24.78\\
1.5 & 5 & 20.53 & 21.61 & 22.66\\
\midrule
\multicolumn{2}{c}{Mean} & 22.73 & 23.38 & 24.14\\\bottomrule
\end{tabular}
\caption{Peak signal-to-noise ratio (dB) for the matched reconstructions, with unit peak pressure.}\label{tab:psnr}
\end{table}
\FloatBarrier

\subsection{Reconstruction under increased attenuation}
\begin{figure}[htbp]\centering
\includegraphics[width=\textwidth]{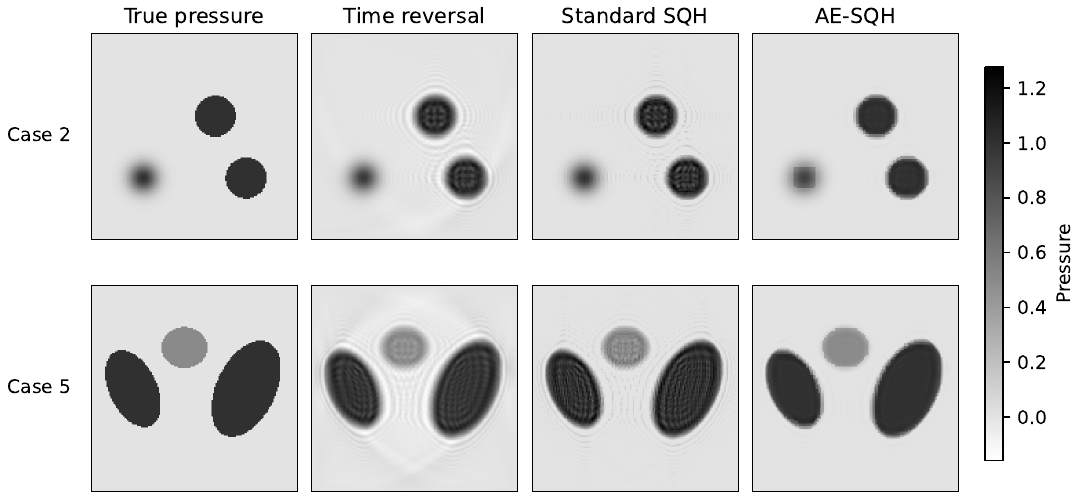}
\caption{Initial-pressure recovery at the higher attenuation target $A_1=1.5$ dB/cm for Cases 2 and 5. All panels share the same pressure scale.}\label{fig:high}
\end{figure}

\begin{figure}[htbp]\centering
\includegraphics[width=\textwidth]{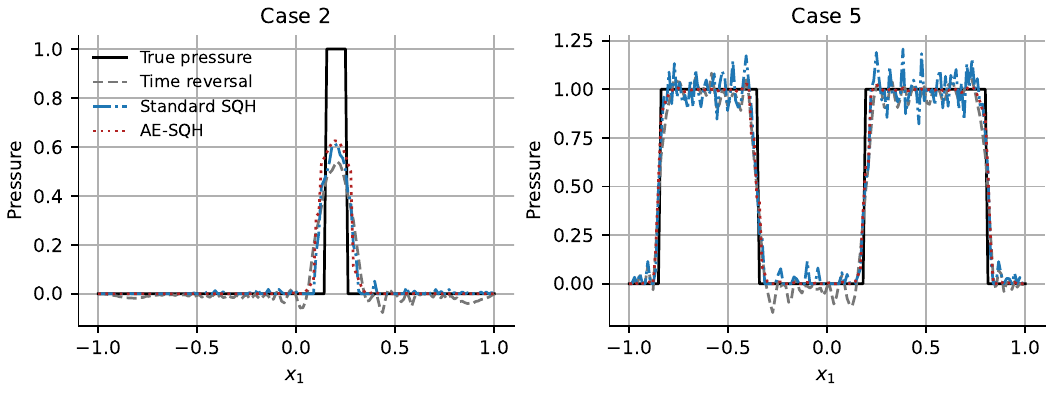}
\caption{Central pressure profiles for Cases 2 and 5 at $A_1=1.5$ dB/cm.}\label{fig:cross}
\end{figure}

We evaluate Cases 2 and 5 at $A_1=1.5$ dB/cm using the same selected parameters and their respective calibrated coefficient laws. These two cases contain the three-object and heart--lung pressure geometries. Figure~\ref{fig:high} presents the reconstruction panels, and Figure~\ref{fig:cross} compares their central pressure profiles at the grid row nearest to $x_2=0$ on the positive side. AE-SQH attains SSIM $0.94573$ for Case 2 and $0.90098$ for Case 5, compared with $0.79833$ and $0.65569$ for standard SQH. The MSE reductions relative to time reversal are $28.2\%$ and $38.7\%$, respectively. These results demonstrate the reconstruction performance under the higher calibrated attenuation target, including the space--time-dependent coefficient in Case 5. Across the seven matched conditions, AE-SQH yields the smallest MSE and the largest SSIM and PSNR in every comparison. The mean MSE decreases by $29.9\%$ relative to time reversal and $17.5\%$ relative to standard SQH; the mean SSIM is $0.91748$.
\FloatBarrier

\subsection{Reconstruction from noisy measurements}\label{subsec:noisy}
To assess sensitivity to measurement perturbations, we generate noisy traces from the independently simulated clean data $g_h$ using
\[
 g_h^{\delta}=g_h+\nu\|g_h\|_F\frac{\zeta}{\|\zeta\|_F},\qquad \frac{\|g_h^{\delta}-g_h\|_F}{\|g_h\|_F}=\nu,
\]
where $\zeta$ consists of standard Gaussian samples at the detector and time indices, with its initial-time row set to zero. Here $\|\cdot\|_F$ denotes the Frobenius norm of the trace array. The pseudorandom generator uses seed 7123. For each condition the three methods use identical noisy traces. SQH and AE-SQH retain zero initialization, the independently selected regularization strengths for AE-SQH, the common amplitude and sparsity parameters, and the accepted-update stopping policy used in the clean-data comparisons.
Table~\ref{tab:noisy-accuracy} presents eight matched noisy-data conditions: Cases 2 and 5 at $A_1=0.5$ dB/cm with $5\%$ noise, and the same two cases at $A_1=1.5$ dB/cm with $1\%$, $5\%$, and $10\%$ noise. Table~\ref{tab:noisy-iterations} reports PSNR and accepted iterations. Across these conditions, the mean MSE values for time reversal, standard SQH and AE-SQH are $0.006681$, $0.005467$ and $0.004421$, respectively, and the corresponding mean SSIM values are $0.55976$, $0.68541$ and $0.91679$.
AE-SQH yields the smallest MSE and largest SSIM in every reported noisy-data comparison. For the two high-attenuation cases, increasing the relative noise from $1\%$ to $10\%$ changes the AE-SQH SSIM from $0.94603$ to $0.94503$ (Case 2) and from $0.90096$ to $0.89496$ (Case 5). The corresponding standard-SQH values change from $0.79794$ to $0.74292$ and from $0.65452$ to $0.55285$. These results quantify structural preservation under the prescribed measurement perturbations.
\begin{table}[htbp]\centering\small
\setlength{\tabcolsep}{4pt}
\begin{tabular}{ccrrrrrrr}\toprule
 & & & \multicolumn{3}{c}{MSE ($\times10^{-3}$)} & \multicolumn{3}{c}{SSIM}\\
\cmidrule(lr){4-6}\cmidrule(lr){7-9}
$A_1$ & Case & $100\nu$ & TR & SQH & AE-SQH & TR & SQH & AE-SQH\\\midrule
0.5 & 2 & 5 & 4.3991 & 3.9766 & 3.4625 & 0.63829 & 0.74040 & 0.93112\\
0.5 & 5 & 5 & 8.4583 & 7.2634 & 5.7428 & 0.46381 & 0.58183 & 0.87072\\
1.5 & 2 & 1 & 4.6328 & 3.8007 & 3.2956 & 0.64925 & 0.79794 & 0.94603\\
1.5 & 2 & 5 & 4.6406 & 3.8136 & 3.2877 & 0.64814 & 0.78670 & 0.94596\\
1.5 & 2 & 10 & 4.6685 & 3.8579 & 3.2993 & 0.63801 & 0.74292 & 0.94503\\
1.5 & 5 & 1 & 8.8449 & 6.8992 & 5.4317 & 0.48977 & 0.65452 & 0.90096\\
1.5 & 5 & 5 & 8.8661 & 6.9632 & 5.4329 & 0.48339 & 0.62610 & 0.89955\\
1.5 & 5 & 10 & 8.9411 & 7.1609 & 5.4124 & 0.46739 & 0.55285 & 0.89496\\
\bottomrule\end{tabular}
\caption{MSE and thirteen-pixel SSIM for matched noisy-data reconstructions. The attenuation target $A_1$ is expressed in dB/cm, and $100\nu$ is the relative measurement-noise percentage.}\label{tab:noisy-accuracy}
\end{table}
\begin{table}[htbp]\centering\small
\begin{tabular}{ccrrrrrr}\toprule
 & & & \multicolumn{3}{c}{PSNR (dB)} & \multicolumn{2}{c}{Accepted steps}\\
\cmidrule(lr){4-6}\cmidrule(lr){7-8}
$A_1$ & Case & $100\nu$ & TR & SQH & AE-SQH & SQH & AE-SQH\\\midrule
0.5 & 2 & 5 & 23.57 & 24.00 & 24.61 & 102 & 89\\
0.5 & 5 & 5 & 20.73 & 21.39 & 22.41 & 103 & 101\\
1.5 & 2 & 1 & 23.34 & 24.20 & 24.82 & 100 & 95\\
1.5 & 2 & 5 & 23.33 & 24.19 & 24.83 & 107 & 89\\
1.5 & 2 & 10 & 23.31 & 24.14 & 24.82 & 102 & 89\\
1.5 & 5 & 1 & 20.53 & 21.61 & 22.65 & 112 & 93\\
1.5 & 5 & 5 & 20.52 & 21.57 & 22.65 & 110 & 89\\
1.5 & 5 & 10 & 20.49 & 21.45 & 22.67 & 111 & 85\\
\bottomrule\end{tabular}
\caption{PSNR and accepted-step counts for matched noisy-data comparisons. The two iterative reconstructions satisfy the prescribed practical stopping rule.}\label{tab:noisy-iterations}
\end{table}
\begin{figure}[htbp]\centering
\includegraphics[width=\textwidth]{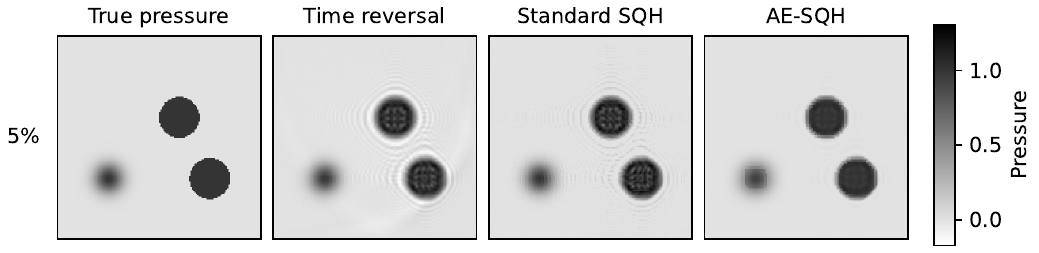}
\caption{Case 2 at $A_1=0.5$ dB/cm with relative measurement noise 5\%. Columns show the true pressure, time reversal, standard SQH and AE-SQH on a common pressure scale.}\label{fig:noisy_level0p5_case2}
\end{figure}
\begin{figure}[htbp]\centering
\includegraphics[width=\textwidth]{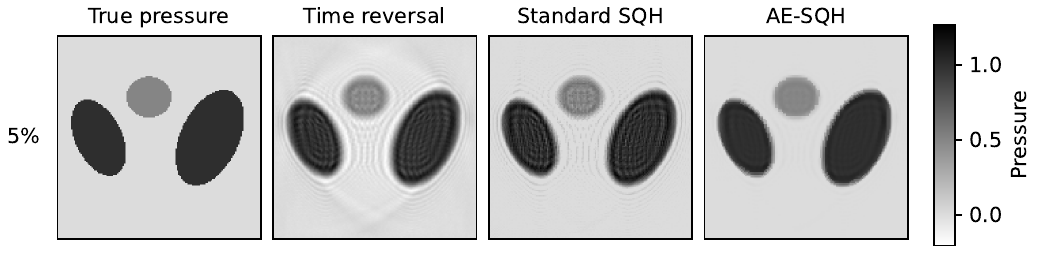}
\caption{Case 5 at $A_1=0.5$ dB/cm with relative measurement noise 5\%. Columns show the true pressure, time reversal, standard SQH and AE-SQH on a common pressure scale.}\label{fig:noisy_level0p5_case5}
\end{figure}
\begin{figure}[htbp]\centering
\includegraphics[width=\textwidth]{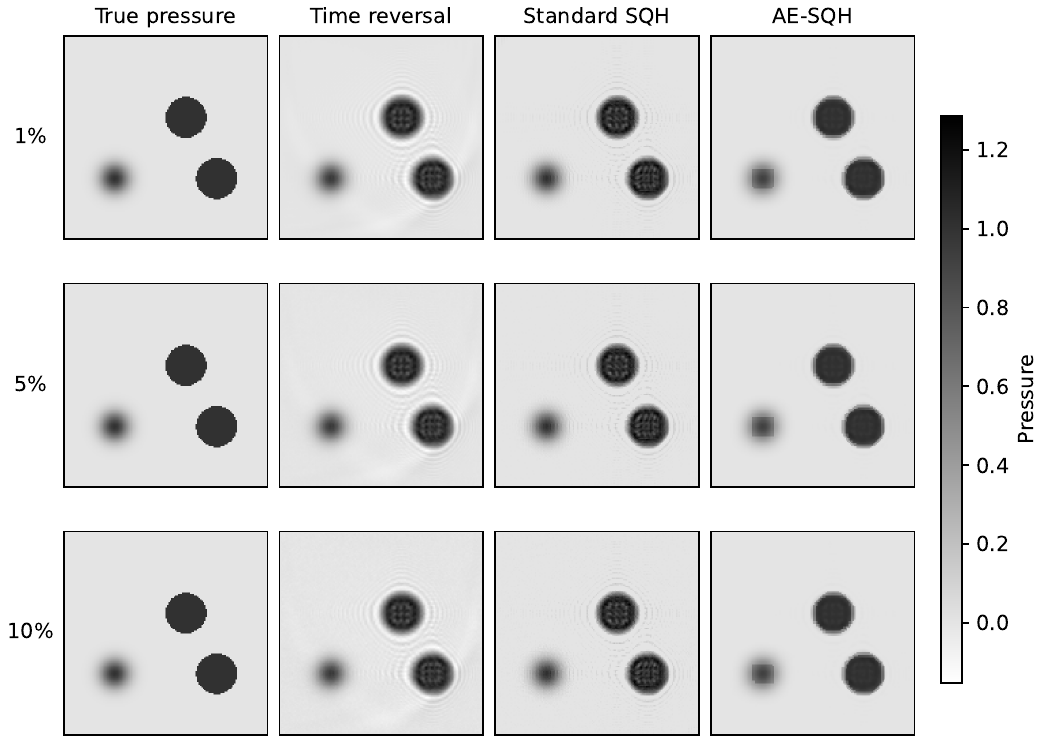}
\caption{Case 2 at $A_1=1.5$ dB/cm with relative measurement noise 1\%, 5\%, 10\%. Columns show the true pressure, time reversal, standard SQH and AE-SQH on a common pressure scale.}\label{fig:noisy_level1p5_case2}
\end{figure}
\begin{figure}[htbp]\centering
\includegraphics[width=\textwidth]{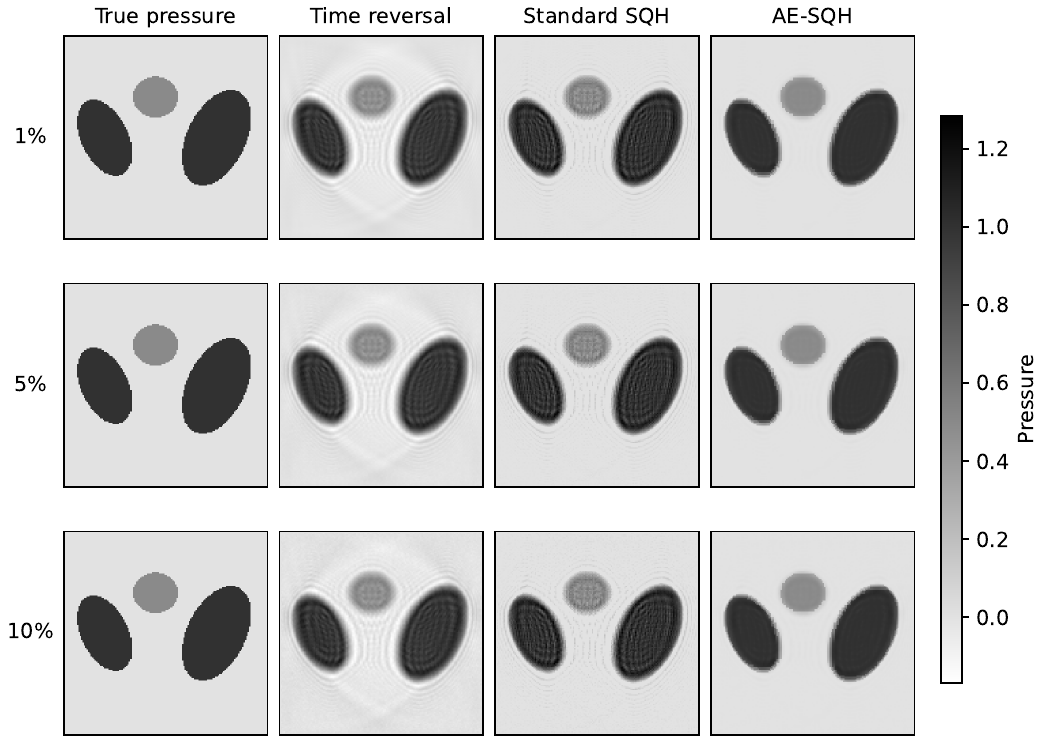}
\caption{Case 5 at $A_1=1.5$ dB/cm with relative measurement noise 1\%, 5\%, 10\%. Columns show the true pressure, time reversal, standard SQH and AE-SQH on a common pressure scale.}\label{fig:noisy_level1p5_case5}
\end{figure}
\FloatBarrier

\subsection{Reconstruction with partial measurements and acoustic-coefficient uncertainty}\label{subsec:additional}
The following experiments retain the independent measurements at $A_1=1.5$ dB/cm and the validation-selected regularization parameters. For Case 2, the detector subset $\Gamma_{\vartheta}$ consists of boundary nodes whose polar angles, measured about the center of the square, lie in $[\pi-\vartheta/2,\pi+\vartheta/2]$. The angular apertures $\vartheta=270^\circ$ and $180^\circ$ retain 448 and 298 of the 596 detector nodes, respectively. In the restricted observation setting, the misfit in \eqref{eq:misfit} is evaluated over $\Gamma_{\vartheta}$ with the original boundary and temporal quadrature weights. The observation restriction is a coordinate projection, and its discrete transpose inserts the measured-channel residuals at the corresponding nodes. The regularizer and augmented Hamiltonian update are unchanged. The sufficient-decrease and stationarity arguments in Section~\ref{sec:convergence} apply to this restricted observation map under the stated hypotheses. Time reversal uses the recorded traces on $\Gamma_{\vartheta}$ and homogeneous Dirichlet data on the complementary boundary. Both SQH methods evaluate the misfit over the retained detector channels.

To quantify acoustic model sensitivity in Case 5, we reconstruct the same full-view traces with two separate perturbations: the sound speed is multiplied by $1.05$, or the viscoelastic coefficient $d(\xx,t)$ is multiplied by $1.20$. The remaining propagation coefficients, including the nonlinear coefficient and memory relaxation rate, retain their nominal values. Time reversal uses the corresponding sound speed in its lossless equation, so the perturbation of $d$ leaves its reconstruction unchanged. These controlled reconstruction-model errors isolate the sensitivity to each acoustic coefficient. All eight iterative calculations satisfy the accepted-update stopping rule and sufficient-decrease test.

\begin{figure}[htbp]\centering
\includegraphics[width=0.94\textwidth]{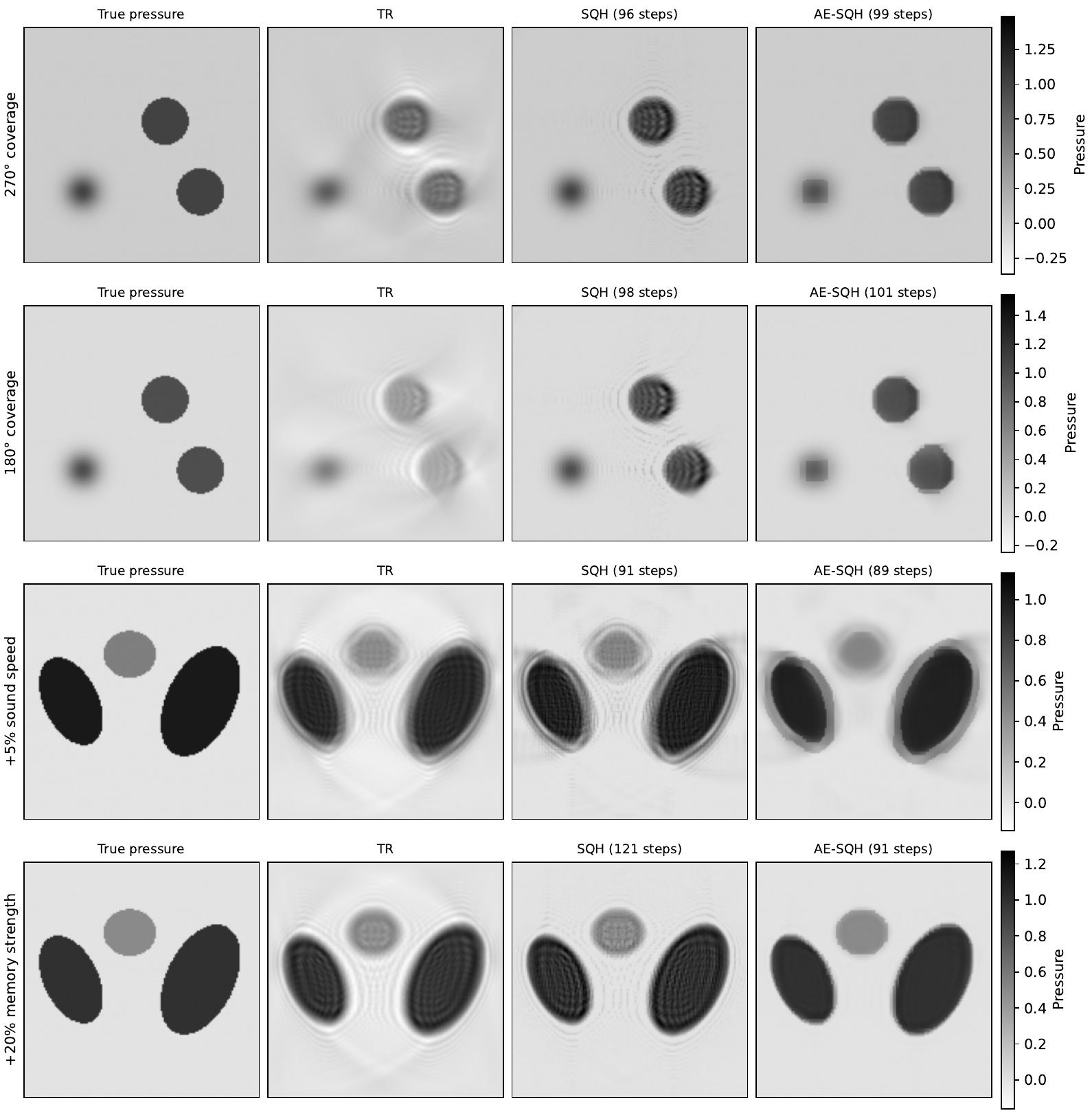}
\caption{Pressure reconstructions for partial boundary coverage and acoustic-coefficient uncertainty. Each row uses a common signed pressure range. The columns show the true pressure, time reversal, standard SQH and AE-SQH.}\label{fig:additional}
\end{figure}

Tables~\ref{tab:additional-accuracy} and \ref{tab:additional-steps} report the quantitative comparisons, and Figure~\ref{fig:additional} displays the pressure fields. At angular apertures of $270^\circ$ and $180^\circ$, AE-SQH attains SSIM $0.93395$ and $0.90854$, respectively, with the smallest MSE in both comparisons. The $20\%$ increase in memory strength yields AE-SQH SSIM $0.91079$ and MSE $0.0049754$. The $5\%$ sound-speed perturbation produces a larger reconstruction error than the nominal-coefficient experiment: AE-SQH yields SSIM $0.58766$, the highest among the three methods, and MSE $0.0213691$, while time reversal yields the smallest MSE, $0.0208529$. This comparison quantifies the different sensitivities of structural similarity and amplitude accuracy to sound-speed uncertainty.
\begin{table}[htbp]\centering\small
\setlength{\tabcolsep}{4pt}
\begin{tabular}{lcrrrrrr}\toprule
 & & \multicolumn{3}{c}{MSE ($\times10^{-3}$)} & \multicolumn{3}{c}{SSIM}\\
\cmidrule(lr){3-5}\cmidrule(lr){6-8}
Configuration & Case & TR & SQH & AE-SQH & TR & SQH & AE-SQH\\\midrule
$270^\circ$ & 2 & 14.4581 & 4.8322 & 3.8264 & 0.43224 & 0.79334 & 0.93395\\
 $180^\circ$ & 2 & 30.0879 & 5.3347 & 4.8982 & 0.35000 & 0.81832 & 0.90854\\
$c\times1.05$ & 5 & 20.8529 & 23.1430 & 21.3691 & 0.38192 & 0.50486 & 0.58766\\
$d\times1.20$ & 5 & 8.8449 & 6.8112 & 4.9754 & 0.49030 & 0.65792 & 0.91079\\
\bottomrule\end{tabular}
\caption{Reconstruction accuracy under partial boundary coverage and acoustic-coefficient errors, using the thirteen-pixel SSIM window. All measurements are generated with the nominal model at $A_1=1.5$ dB/cm.}\label{tab:additional-accuracy}
\end{table}
\begin{table}[htbp]\centering\small
\begin{tabular}{lcrrrrr}\toprule
 & & \multicolumn{3}{c}{PSNR (dB)} & \multicolumn{2}{c}{Accepted steps}\\
\cmidrule(lr){3-5}\cmidrule(lr){6-7}
Configuration & Case & TR & SQH & AE-SQH & SQH & AE-SQH\\\midrule
$270^\circ$ & 2 & 18.40 & 23.16 & 24.17 & 96 & 99\\
 $180^\circ$ & 2 & 15.22 & 22.73 & 23.10 & 98 & 101\\
$c\times1.05$ & 5 & 16.81 & 16.36 & 16.70 & 91 & 89\\
$d\times1.20$ & 5 & 20.53 & 21.67 & 23.03 & 121 & 91\\
\bottomrule\end{tabular}
\caption{PSNR and accepted-step counts for the partial-measurement and acoustic-coefficient-error experiments.}\label{tab:additional-steps}
\end{table}
\FloatBarrier

\subsection{Accepted-step termination and periodic-refresh energy diagnostics}
\begin{figure}[htbp]\centering
\includegraphics[width=\textwidth]{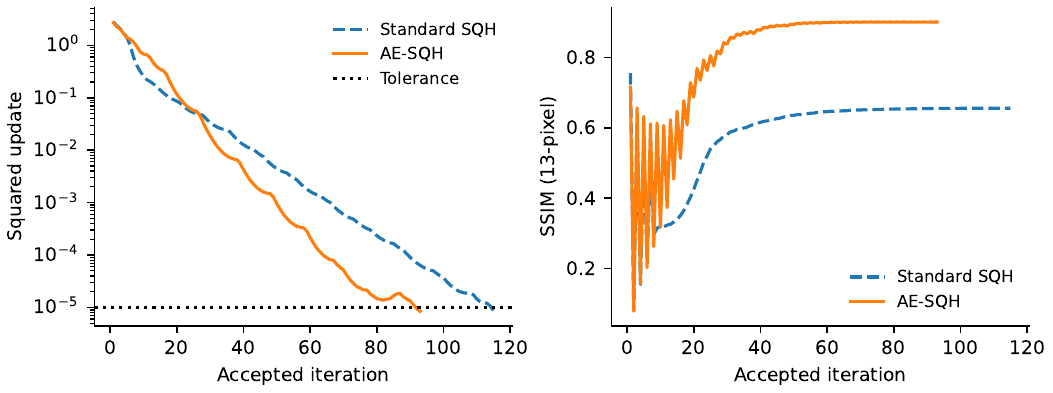}
\caption{Accepted squared updates and structural similarity histories for Case 5 at $A_1=1.5$ dB/cm. Image-quality metrics are evaluated for diagnostics; the squared-update criterion determines termination.}\label{fig:history}
\end{figure}

\begin{figure}[htbp]\centering
\includegraphics[width=\textwidth]{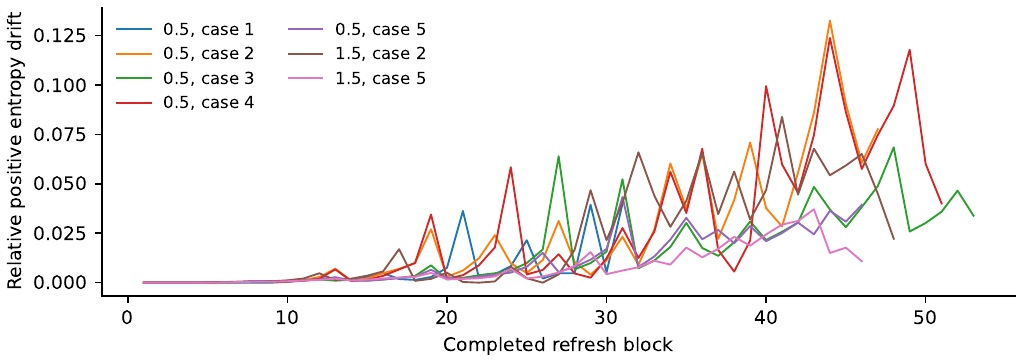}
\caption{Positive entropy drift relative to the frozen-objective decrease plus the spatial majorization gap. The legend identifies the attenuation target and case.}\label{fig:drift}
\end{figure}

All seven matched clean-data reconstructions satisfy the practical stopping rule in \eqref{eq:practical-stop} and the numerical sufficient-decrease test in \eqref{eq:SQH-decrease}. Table~\ref{tab:iterations} gives the accepted-step counts and final squared updates. The average number of accepted steps is $101.43$ for standard SQH and $93.00$ for AE-SQH. The iteration counts quantify outer iterations; the coupled Hamiltonian additionally uses inner optimization. Figure~\ref{fig:history} shows the update norms and SSIM history for the high-attenuation heart--lung experiment. The final AE-SQH frozen and refreshed projected residuals are $0.10481$ and $0.11011$, respectively, with a maximum weight discrepancy of $0.07823$. These diagnostics quantify first-order optimality at practical termination and complement the asymptotic stationarity analysis. The stopping index is determined exclusively from the accepted updates.
\begin{table}[htbp]\centering\small
\begin{tabular}{ccrrrr}\toprule
 & & \multicolumn{2}{c}{Accepted steps} & \multicolumn{2}{c}{Final squared update ($\times10^{-6}$)}\\
\cmidrule(lr){3-4}\cmidrule(lr){5-6}
$A_1$ & Case & SQH & AE-SQH & SQH & AE-SQH\\\midrule
0.5 & 1 & 83 & 63 & 9.6929 & 0.1345\\
0.5 & 2 & 99 & 95 & 8.8918 & 9.1542\\
0.5 & 3 & 103 & 107 & 9.8755 & 9.6878\\
0.5 & 4 & 99 & 103 & 9.6909 & 8.4858\\
0.5 & 5 & 103 & 93 & 9.6524 & 9.5324\\
1.5 & 2 & 108 & 97 & 9.8201 & 7.9790\\
1.5 & 5 & 115 & 93 & 8.6257 & 8.4629\\
\bottomrule\end{tabular}
\caption{Accepted-step termination for the matched conditions. Both methods use the squared-update tolerance $10^{-5}$; AE-SQH uses the additional refresh safeguard.}\label{tab:iterations}
\end{table}
For each complete two-step refresh block, we compute the exact energy balance in \eqref{eq:exact-block} from the stored frozen-objective decrease, spatial majorization gap and entropy variation. Table~\ref{tab:drift} summarizes the maximum positive drift ratio $(\Delta_j^E)_+/(A_j+B_j)$ and the smallest composite energy decrease in each sequence. Figure~\ref{fig:drift} presents the ratio histories. Across all 322 complete blocks, the composite energy decrease is positive and the largest ratio is $0.13257$ (rounded upward). Consequently, the finite recorded blocks satisfy the relative drift inequality \eqref{eq:relative-drift} with $\rho=0.14$ and $e_j=0$. This observed finite-block property illustrates the sufficient condition of Theorem~\ref{th:relative-drift}; its asymptotic conclusion concerns infinite sequences satisfying the theorem's hypotheses.
\begin{table}[htbp]\centering\small
\begin{tabular}{ccrrr}\toprule
$A_1$ & Case & Complete blocks & Maximum drift ratio & Minimum energy decrease\\\midrule
0.5 & 1 & 31 & 0.039880 & $1.198\times10^{-4}$\\
0.5 & 2 & 47 & 0.132560 & $4.971\times10^{-5}$\\
0.5 & 3 & 53 & 0.068431 & $4.208\times10^{-5}$\\
0.5 & 4 & 51 & 0.123776 & $2.939\times10^{-5}$\\
0.5 & 5 & 46 & 0.043330 & $5.580\times10^{-5}$\\
1.5 & 2 & 48 & 0.083839 & $5.473\times10^{-5}$\\
1.5 & 5 & 46 & 0.037101 & $4.957\times10^{-5}$\\
\bottomrule\end{tabular}
\caption{Computed periodic-refresh energy diagnostics for AE-SQH with the selected regularization strengths.}\label{tab:drift}
\end{table}
\FloatBarrier

\subsection{Measurement-grid refinement}\label{subsec:refinement}
For Case 5 at the higher attenuation target, independent data simulations on $225\times225$, $301\times301$ and $451\times451$ detector-square grids quantify the discretization sensitivity of the boundary traces. The successive relative trace discrepancies after interpolation to the common detector and time samples are $0.07054$ and $0.06680$. The test pressure contains sharp interfaces, whose discrete representation varies with grid resolution. These comparisons quantify the residual measurement discretization uncertainty of the $301\times301$ data generation used in the matched study. The numerical evaluation uses synthetic observations with the measurement perturbations described in Section~\ref{subsec:noisy} and the restricted detector coverage and acoustic-coefficient perturbations described in Section~\ref{subsec:additional}.

\section{Conclusion}\label{sec:Conclusion}
We developed an adaptive entropy-weighted SQH framework for initial-pressure reconstruction governed by a nonlinear viscoelastic wave equation. The recursive memory discretization and consistent discrete adjoint support a coupled initial-control Hamiltonian containing spatially adaptive differences and normalized weighted entropy. The regularizer bounds, spatial majorization identity and exact periodic-refresh energy balance provide a mathematical foundation for the algorithm. Under the stated drift, augmentation and inner-residual conditions, the analysis establishes self-consistent frozen-weight stationarity and a quantitative bound on the best squared projected residual. The pressure-form Westervelt term incorporates the leading quadratic acoustic correction, while the single-relaxation kernel represents hereditary attenuation. The tissue-inspired calibration at a reference pressure of $10$ kPa places the synthetic measurements in the weakly nonlinear regime, consistent with the small acoustic amplitudes of conventional PAT. Independent regularization assessment and fine-grid measurement generation support reconstruction on a $150\times150$ grid. Across seven matched clean-data conditions, AE-SQH achieves mean SSIM $0.91748$ and reduces mean MSE by $29.9\%$ relative to lossless time reversal and $17.5\%$ relative to standard SQH. The eight matched noisy-data conditions yield mean AE-SQH SSIM $0.91679$, compared with $0.55976$ for time reversal and $0.68541$ for standard SQH. For partial boundary coverage, AE-SQH yields SSIM $0.93395$ at $270^\circ$ and $0.90854$ at $180^\circ$. The memory-strength and sound-speed perturbations quantify complementary aspects of acoustic-model sensitivity, with the sound-speed perturbation producing the larger reconstruction error. The comparison between SQH and AE-SQH assesses the combined adaptive regularization under the common nonlinear viscoelastic model. The energy diagnostics from 322 completed clean-data refresh blocks illustrate the relative drift estimate, linking the finite numerical behavior to the mathematical convergence analysis. The numerical results demonstrate the reconstruction accuracy and structural preservation of AE-SQH across the tested measurement and acoustic-coefficient conditions. The mathematical contribution comprises the coupled adaptive Hamiltonian reconstruction, consistent discrete sensitivity and conditional stationarity analysis for the nonlinear forward operator. The numerical comparisons establish the performance of this reconstruction framework within the specified weakly nonlinear, attenuating regime.

\section*{Code and data availability}
The computational implementation uses Python. The analytical phantom definitions, medium parameters, measurement-generation procedure, inversion discretization, and stopping rules are specified in the text. The associated computational files contain the reconstruction scripts and numerical histories for the reported experiments.

\section*{Acknowledgment}
The work of S. Roy was supported by the US National Science Foundation Grant No. DMS-2309491.

\begingroup
\small
\bibliographystyle{unsrt}
\bibliography{references}

@article{Roy2023,
  title={Radon transform with Gaussian beam: Theoretical and numerical reconstruction scheme},
  author={Roy, S. and Jeon, G. and Moon, S.},
  journal={Applied Mathematics and Computation},
  volume={452},
  pages={128024},
  year={2023},
  publisher={Elsevier}
}

@article{Roy2022,
  title={A New Nonlinear Sparse Optimization Framework in Ultrasound-Modulated Optical Tomography},
  author={Roy, S.},
  journal={IEEE Transactions on Computational Imaging},
  volume={8},
  pages={1--11},
  year={2022},
  publisher={IEEE}
}

@article{Roy2025,
  title={A {PINN}-driven game-theoretic framework in limited data photoacoustic tomography},
  author={Roy, S. and Pal, S.},
  journal={Inverse Problems},
  year={2025}
}

@article{breit19a,
  title={A sequential quadratic Hamiltonian scheme for solving non-smooth quantum control problems with sparsity},
  author={Breitenbach, T. and Borz{\`\i}, A.},
  journal={Journal of Computational and Applied Mathematics},
  volume={369},
  pages={112583},
  year={2020},
  publisher={Elsevier}
}

@article{breit19,
  title={On the {SQH} scheme to solve nonsmooth PDE optimal control problems},
  author={Breitenbach, T. and Borz{\`\i}, A.},
  journal={Numerical Functional Analysis and Optimization},
  volume={40},
  number={13},
  pages={1489--1531},
  year={2019},
  publisher={Taylor \& Francis}
}

@article{breit18,
  title={A sequential quadratic Hamiltonian method for solving parabolic optimal control problems with discontinuous cost functionals},
  author={Breitenbach, T. and Borzi, A.},
  journal={Journal of Dynamical and Control Systems},
  volume={25},
  number={3},
  pages={403--435},
  year={2019},
  publisher={Springer}
}

@book{Borzi2023,
  title={The Sequential Quadratic Hamiltonian Method: Solving Optimal Control Problems},
  author={Borz{\`\i}, A.},
  series={Chapman and Hall/CRC Numerical Analysis and Scientific Computing Series},
  year={2023},
  publisher={Taylor \& Francis}
}

@article{moonip24,
doi = {10.1088/1361-6420/ad42cd},
url = {https://dx.doi.org/10.1088/1361-6420/ad42cd},
year = {2024},
month = {may},
publisher = {IOP Publishing},
volume = {40},
number = {6},
pages = {065009},
author = {Kim, S. and Moon, S. and Seo, I.},
title = {Reconstruction of the initial data from the trace of the solutions on an infinite time cylinder of damped wave equations},
journal = {Inverse Problems}
}

@article{moonzangerlip19,
	doi = {10.1088/1361-6420/ab2a30},
	year = 2019,
	month = {oct},
	publisher = {{IOP} Publishing},
	volume = {35},
	number = {11},
	pages = {114005},
	author = {G. Zangerl and S. Moon and M. Haltmeier},
	title = {Photoacoustic tomography with direction dependent data: an exact series reconstruction approach},
	journal = {Inverse Problems}
}

@article{anastasiozmr07,
  author={M. A Anastasio and J. Zhang and D. Modgil and P. J La Rivi\`{e}re},
  title={Application of inverse source concepts to photoacoustic tomography},
  journal={Inverse Problems},
  volume={23},
  number={6},
  pages={S21},
  url={http://stacks.iop.org/0266-5611/23/i=6/a=S03},
  year={2007}
}

@article{ammaribjk10,
author = {H. Ammari and E. Bossy and V. Jugnon and H. Kang},
title = {Mathematical Modeling in Photoacoustic Imaging of Small Absorbers},
journal = {SIAM Review},
volume = {52},
number = {4},
pages = {677-695},
year = {2010},
doi = {10.1137/090748494},
URL = {         http://dx.doi.org/10.1137/090748494},
eprint = {         http://dx.doi.org/10.1137/090748494}
}

@article{Gao12,
author = {Gao, H. and Osher, S. and Zhao, H.},
journal = {Mathematical Modeling in Biomedical Imaging II, Lecture Notes in Mathematics 2035, Springer, Heidelberg},
pages = {131--158},
title = {{Quantitative Photoacoustic Tomography}},
year = {2012}
}

@book{scherzer15,
  title      = {Handbook of Mathematical Methods in Imaging},
  address    = {New York},
  doi        = {10.1007/978-1-4939-0790-8},
  edition    = {2},
  editor     = {Scherzer, O.},
  isbn       = {978-1-4939-0789-2},
  publisher  = {Springer},
  year       = {2015},
}

@article{Dey2024,
  title={A high contrast and resolution reconstruction algorithm in quantitative photoacoustic tomography},
  author={Dey, A. and Borz{\`\i}, A. and Roy, S.},
  journal={Journal of Computational and Applied Mathematics},
  pages={116065},
  year={2024},
  publisher={Elsevier}
}

@article{bell80,
  title={On the Production and Reproduction of Sound by Light},
  author={Bell, A.G.},
  url={http://books.google.com/books?id=iq9TGwAACAAJ},
  year={1880},
  pages="305-324",
  month={October},
  Journal="American Journal of Science",
  volume="20",
}

@article {elbauss17,
    AUTHOR = {P. Elbau and O. Scherzer and C. Shi},
     TITLE = {Singular values of the attenuated photoacoustic imaging
              operator},
   JOURNAL = {J. Differential Equations},
  FJOURNAL = {Journal of Differential Equations},
    VOLUME = {263},
      YEAR = {2017},
    NUMBER = {9},
     PAGES = {5330--5376},
      ISSN = {0022-0396,1090-2732},
   MRCLASS = {35L15 (35A17 35B30 35R25 35S05 94A08)},
  MRNUMBER = {3688416},
MRREVIEWER = {Michael\ Ruzhansky},
       DOI = {10.1016/j.jde.2017.06.018},
       URL = {https://doi.org/10.1016/j.jde.2017.06.018},
}

@article{homan13,
title = {Multi-wave imaging in attenuating media},
journal = {Inverse Problems and Imaging},
volume = {7},
number = {4},
pages = {1235-1250},
year = {2013},
issn = {1930-8337},
doi = {10.3934/ipi.2013.7.1235},
url = {https://www.aimsciences.org/article/id/bab0adb9-ba16-4214-86da-5e9108cb0102},
author = {A. Homan}
}

@article{nachmansw90,
  title={An equation for acoustic propagation in inhomogeneous media with relaxation losses},
  author={A. I. Nachman and J.F. Smith III and R. C. Waag},
  journal={The Journal of the Acoustical Society of America},
  volume={88},
  number={3},
  pages={1584--1595},
  year={1990},
  publisher={Acoustical Society of America}
}

@incollection {kowars12,
    AUTHOR = {R. Kowar and O. Scherzer},
     TITLE = {Attenuation models in photoacoustics},
 BOOKTITLE = {Mathematical modeling in biomedical imaging. {II}},
    SERIES = {Lecture Notes in Math.},
    VOLUME = {2035},
     PAGES = {85--130},
 PUBLISHER = {Springer, Heidelberg},
      YEAR = {2012},
      ISBN = {978-3-642-22989-3; 978-3-642-22990-9},
   MRCLASS = {92C55},
  MRNUMBER = {3024671},
       DOI = {10.1007/978-3-642-22990-9\_4},
       URL = {https://doi.org/10.1007/978-3-642-22990-9_4},
}

@article{moonjop16,
   author = {{Haltmeier}, M. and {Berer}, T. and {Moon}, S. and {Burgholzer}, P.},
  title={Compressed sensing and sparsity in photoacoustic tomography},
  journal={Journal of Optics},
  volume={18},
  number={11},
  pages={114004},
  url={http://stacks.iop.org/2040-8986/18/i=11/a=114004},
  year={2016}
}

@book{kuchment14book,
  title={The Radon Transform and Medical Imaging},
  author={Kuchment, P.},
  isbn={9781611973280},
  lccn={2013038338},
  series={CBMS-NSF Regional Conference Series in Applied Mathematics},
  url={http://books.google.co.kr/books?id=AbByAgAAQBAJ},
  year={2014},
  publisher={Society for Industrial and Applied Mathematics}
}

@article{palacios16,
doi = {10.1088/0266-5611/32/12/125008},
url = {https://doi.org/10.1088/0266-5611/32/12/125008},
year = {2016},
month = {nov},
publisher = {IOP Publishing},
volume = {32},
number = {12},
pages = {125008},
author = {Palacios, B.},
title = {Reconstruction for multi-wave imaging in attenuating media with large damping coefficient},
journal = {Inverse Problems}
}

@article{liuu15,
doi = {10.1088/0266-5611/31/10/105005},
url = {https://dx.doi.org/10.1088/0266-5611/31/10/105005},
year = {2015},
month = {sep},
publisher = {IOP Publishing},
volume = {31},
number = {10},
pages = {105005},
author = {Liu, H. and Uhlmann, G.},
title = {Determining both sound speed and internal source in thermo- and photo-acoustic tomography},
journal = {Inverse Problems}
}

@article{knoxm20,
doi = {10.1088/1361-6420/ab53fc},
url = {https://dx.doi.org/10.1088/1361-6420/ab53fc},
year = {2020},
month = {jan},
publisher = {IOP Publishing},
volume = {36},
number = {2},
pages = {025002},
author = {Knox, C. and Moradifam, A.},
title = {Determining both the source of a wave and its speed in a medium from boundary measurements},
journal = {Inverse Problems}
}

@article{moonsiims23,
  title={Singular value decomposition of the wave forward operator with radial variable coefficients},
  author={Moon, M. and Hur, I. and Moon, S.},
  journal={SIAM Journal on Imaging Sciences},
  volume={16},
  number={3},
  pages={1520--1534},
  year={2023},
  publisher={SIAM}
}

@article{hwangjmp24,
  title={Implicit learning to determine variable sound speed and the reconstruction operator in photoacoustic tomography},
  author={Hwang, G. and Jeon, G. and Moon, S. and Park, D.},
  journal={arXiv preprint arXiv:2407.09749},
  year={2024}
}

@article{hristovakn08,
doi = {10.1088/0266-5611/24/5/055006},
url = {https://doi.org/10.1088/0266-5611/24/5/055006},
year = {2008},
month = {aug},
publisher = {},
volume = {24},
number = {5},
pages = {055006},
author = {Hristova, Y. and Kuchment, P. and Nguyen, L.},
title = {Reconstruction and time reversal in thermoacoustic tomography in acoustically homogeneous and inhomogeneous media},
journal = {Inverse Problems}
}

@article{stefanovu09,
  author={P. Stefanov and G. Uhlmann},
  title={Thermoacoustic tomography with variable sound speed},
  journal={Inverse Problems},
  volume={25},
  number={7},
  pages={075011},
  url={http://stacks.iop.org/0266-5611/25/i=7/a=075011},
  year={2009}
}

@book{wang09,
  title={Photoacoustic Imaging and Spectroscopy},
  author={Wang, L.V.},
  isbn={9781420059922},
  lccn={2009002051},
  series={Optical Science and Engineering},
  url={http://books.google.co.kr/books?id=QzdHEmUFcXgC},
  year={2009},
  publisher={Taylor \& Francis}
}

@book{Enflo2002,
  title={Theory of nonlinear acoustics in fluids},
  author={Enflo, Bengt O and Hedberg, Claes M},
  volume={67},
  year={2002},
  publisher={Springer Science \& Business Media}
}

@incollection{Ammari2012,
  title={Photoacoustic imaging for attenuating acoustic media},
  author={Ammari, Habib and Bretin, Elie and Jugnon, Vincent and Wahab, Abdul},
  booktitle={Mathematical modeling in biomedical imaging II: optical, ultrasound, and opto-acoustic tomographies},
  pages={57--84},
  year={2012},
  publisher={Springer}
}

@article{gupta2020sparse,
  title   = {Sparse reconstruction of log-conductivity in current density impedance tomography},
  author  = {Gupta, M. and Mishra, R. K. and Roy, S.},
  journal = {Journal of Mathematical Imaging and Vision},
  volume  = {62},
  number  = {2},
  pages   = {189--205},
  year    = {2020},
  publisher = {Springer US},
  doi     = {10.1007/s10851-019-00939-7}
}

@article{gupta2021sparsity,
  title   = {Sparsity-based nonlinear reconstruction of optical parameters in two-photon photoacoustic computed tomography},
  author  = {Gupta, M. and Mishra, R. K. and Roy, S.},
  journal = {Inverse Problems},
  volume  = {37},
  number  = {4},
  pages   = {044001},
  year    = {2021},
  publisher = {IOP Publishing},
  doi     = {10.1088/1361-6420/abe46f}
}

@article{adesokan2018nonlinear,
  title   = {A fully non-linear optimization approach to acousto-electric tomography},
  author  = {Adesokan, B. J. and Knudsen, K. and Krishnan, V. P. and Roy, S.},
  journal = {Inverse Problems},
  volume  = {34},
  number  = {10},
  pages   = {104004},
  year    = {2018},
  publisher = {IOP Publishing},
  doi     = {10.1088/1361-6420/aadf2f}
}

@article{roy2018optimization,
  title   = {A new optimization approach to sparse reconstruction of log-conductivity in acousto-electric tomography},
  author  = {Roy, S. and Borz{\`\i}, A.},
  journal = {SIAM Journal on Imaging Sciences},
  volume  = {11},
  number  = {2},
  pages   = {1759--1784},
  year    = {2018},
  publisher = {Society for Industrial and Applied Mathematics},
  doi     = {10.1137/17M1133954}
}

@article{AcostaPalacios2018MemoryTAT,
  author  = {Acosta, Sebasti\'{a}n and Palacios, Benjam\'{i}n},
  title   = {Thermoacoustic tomography for an integro-differential wave equation modeling attenuation},
  journal = {Journal of Differential Equations},
  volume  = {264},
  number  = {3},
  pages   = {1984--2010},
  year    = {2018},
  doi     = {10.1016/j.jde.2017.10.012}
}

@article{KaltenbacherSchlintl2022FractionalPAT,
  author  = {Kaltenbacher, Barbara and Schlintl, Anna},
  title   = {Fractional time stepping and adjoint based gradient computation in an inverse problem for a fractionally damped wave equation},
  journal = {Journal of Computational Physics},
  volume  = {449},
  pages   = {110789},
  year    = {2022},
  doi     = {10.1016/j.jcp.2021.110789}
}

@article{KaltenbacherMelianiNikolic2024WesterveltMemory,
  author  = {Kaltenbacher, Barbara and Meliani, Mostafa and Nikoli\'{c}, Vanja},
  title   = {Limiting behavior of quasilinear wave equations with fractional-type dissipation},
  journal = {Advanced Nonlinear Studies},
  volume  = {24},
  number  = {3},
  pages   = {748--774},
  year    = {2024},
  doi     = {10.1515/ans-2023-0139}
}

@article{MoonDeyRoy2026,
  author = {Moon, Sunghwan and Dey, Anwesa and Roy, Souvik},
  title = {Photoacoustic Tomography with Time-Dependent Damping: Theoretical and a Convolutional Neural Network-Guided Numerical Inversion Procedure},
  journal = {SIAM Journal on Imaging Sciences},
  volume = {19},
  number = {3},
  pages = {1810--1833},
  year = {2026},
  doi = {10.1137/25M1824215}
}

@article{PeronaMalik1990,
 author={Perona, Pietro and Malik, Jitendra}, title={Scale-space and edge detection using anisotropic diffusion}, journal={IEEE Transactions on Pattern Analysis and Machine Intelligence}, volume={12}, number={7}, pages={629--639}, year={1990}, doi={10.1109/34.56205}}

@article{WangSSIM2004,
 author={Wang, Zhou and Bovik, Alan C. and Sheikh, Hamid R. and Simoncelli, Eero P.}, title={Image quality assessment: from error visibility to structural similarity}, journal={IEEE Transactions on Image Processing}, volume={13}, number={4}, pages={600--612}, year={2004}, doi={10.1109/TIP.2003.819861}}

@article{Shannon1948,
 author={Shannon, Claude E.}, title={A mathematical theory of communication}, journal={Bell System Technical Journal}, volume={27}, pages={379--423, 623--656}, year={1948}}

@article{Byrd1995LBFGSB,
 author={Byrd, Richard H. and Lu, Peihuang and Nocedal, Jorge and Zhu, Ciyou}, title={A limited memory algorithm for bound constrained optimization}, journal={SIAM Journal on Scientific Computing}, volume={16}, number={5}, pages={1190--1208}, year={1995}, doi={10.1137/0916069}}

@article{GuJing2020Acoustics,
 author={Gu, Juanjuan and Jing, Yun},
 title={A modified mixed domain method for modeling acoustic wave propagation in strongly heterogeneous media},
 journal={Journal of the Acoustical Society of America},year={2020},volume={147},number={6},pages={4055--4068},doi={10.1121/10.0001454}
}

@article{LawFrizzellDunn1985,
 author={Law, W. K. and Frizzell, L. A. and Dunn, F.},title={Determination of the nonlinearity parameter {B/A} of biological media},journal={Ultrasound in Medicine and Biology},year={1985},volume={11},number={2},pages={307--318},doi={10.1016/0301-5629(85)90130-9}
}

@article{TarvainenCox2024,
 author={Tarvainen, Tanja and Cox, Ben},
 title={Quantitative photoacoustic tomography: modeling and inverse problems},
 journal={Journal of Biomedical Optics},year={2024},volume={29},number={S1},pages={S11509},doi={10.1117/1.JBO.29.S1.S11509}
}

@article{PoudelLouAnastasio2019,
 author={Poudel, Joemini and Lou, Yang and Anastasio, Mark A.},
 title={A survey of computational frameworks for solving the acoustic inverse problem in three-dimensional photoacoustic computed tomography},
 journal={Physics in Medicine and Biology},year={2019},volume={64},number={14},pages={14TR01},doi={10.1088/1361-6560/ab2017}
}

@article{TreebyZhangCox2010,
 author={Treeby, Bradley E. and Zhang, Edward Z. and Cox, B. T.},
 title={Photoacoustic tomography in absorbing acoustic media using time reversal},
 journal={Inverse Problems},year={2010},volume={26},number={11},pages={115003},doi={10.1088/0266-5611/26/11/115003}
}

@article{Treeby2013Filtering,
 author={Treeby, Bradley E.},
 title={Acoustic attenuation compensation in photoacoustic tomography using time-variant filtering},
 journal={Journal of Biomedical Optics},year={2013},volume={18},number={3},pages={036008},doi={10.1117/1.JBO.18.3.036008}
}

@article{Huang2012Heterogeneity,
 author={Huang, Chao and Nie, Liming and Schoonover, Robert W. and Wang, Lihong V. and Anastasio, Mark A.},
 title={Photoacoustic computed tomography correcting for heterogeneity and attenuation},
 journal={Journal of Biomedical Optics},year={2012},volume={17},number={6},pages={061211},doi={10.1117/1.JBO.17.6.061211}
}

@article{KaltenbacherNonlinear2015,
 author={Kaltenbacher, Barbara},title={Mathematics of nonlinear acoustics},
 journal={Evolution Equations and Control Theory},year={2015},volume={4},number={4},pages={447--491},doi={10.3934/eect.2015.4.447}
}

@article{Parker2022PowerLaws,
 author={Parker, Kevin J.},title={Power laws prevail in ultrasound-tissue interactions},
 journal={Physics in Medicine and Biology},year={2022},volume={67},number={9},doi={10.1088/1361-6560/ac637e}
}
\endgroup
\end{document}